\documentclass{amsart}

  \usepackage{url}
  
  \usepackage{tikz}
  
   \usepackage[all]{xy}
   
   \usepackage{graphicx}
   \usepackage{subcaption}

  \usepackage{epsf,epsfig,amsfonts,graphicx,color}

\usepackage{hyperref}
\hypersetup{draft=false}

\hypersetup{citecolor=DeepPink4}
\hypersetup{linkcolor=DarkRed}
\hypersetup{urlcolor=DarkBlue}

\usepackage{cleveref}
\usepackage{float}
  
\usepackage{amsmath,amssymb}
 \usepackage{url}

\newcommand{\rmont}[1]{\marginpar{\scriptsize\color{red}#1 -RM}}
\definecolor{stevegreen}{RGB}{0,120,60}

 \def\R{\mathbb R}
\def\bP{\mathbb P}
\def\C{\mathbb C}

 \def \S {\mathbb S}

\newtheorem{remark}{Remark}[section]

\newtheorem{question}{Question}

\newcommand{\green}[1]{\color{stevegreen}#1\color{black}}

\author[I. Hristov]{Ivan Hristov}
\address{Faculty of Mathematics and Informatics, Sofia University, 5 James Bourchier blvd., Sofia 1164, Bulgaria.}
\email{ivanh@fmi.uni-sofia.bg} 

\author[R. Hristova]{Radoslova  Hristova}
\address{Faculty of Mathematics and Informatics, Sofia University, 5 James Bourchier blvd., Sofia 1164, Bulgaria.}
\email{radoslava@fmi.uni-sofia.bg}

 \author[R. Montgomery]{Richard Montgomery}
\address{University of California, Santa Cruz, Santa Cruz, CA 95064, USA }
\email{rmont@ucsc.edu}

\author[S. Trettel] {Steve Trettel}
\address{University of San Francisco,  San Francisco, CA , USA}
\email{strettel@usfca.edu}

\begin{document}

\title{Surveying three-body   brake orbits }

\begin{abstract}
A brake orbit    is a solution to the three-body problem  for which all  bodies simultaneously have zero velocity at some instant.
 By way of the  initial brake condition  we   identify the   moduli space of  brake orbits  
with the upper hemisphere of the shape sphere.    Every brake orbit not ending in triple collision suffers infinitely many syzygies (collinearities).
By recording   the first $k$ syzygies we    decompose  this moduli space of orbits into  domains known as $k$-cylinder sets. 
Here we rerun a number of archetypal numerical experiments on brake orbits yielding representations for   $k$-cylinder sets,  escape (or Julia) sets,
and periodic orbit location and statistics.  We were struck by the intricacy of   the   pictures coming out of the numerics.
The experiments are driven by and  inform seven  open questions concerning brake orbits.   We present  new results concerning
100s of stable collinear and nearly collinear periodic brake orbits and   a new question regarding continuity and differentiabiilty of the $k$th brake-to-syzygy map. 
\end{abstract} 
\maketitle

   A brake orbit in the three-body problem is a  
  solution   in  which all three bodies are instantaneously at rest
at some instant.   The three bodies  have   ``braked'' --  or come to a complete stop -- at that instant.    ``Freefall'' is often used as a  synonym for  ``brake''.  For a   survey  and some history of brake orbits see \cite{Montgomery_Dropping}.  

 Brake orbits are easy to come by with a  good numerical integrator.  Choose numerical values for the three masses.
 Place the three point masses on the plane and  {\it drop them}: let Newtonian gravity dictate their consequent motion.    Thus we   solve the   ODEs 
 defining  the three-body problem,  taking for initial conditions those defined by the placements of the point masses   with all   initial  velocities  zero.   The study of the resulting family of solutions as
 we  vary the placements  is   called the {\it freefall three-body problem}.  

\begin{figure} [H]
  \centerline{\includegraphics{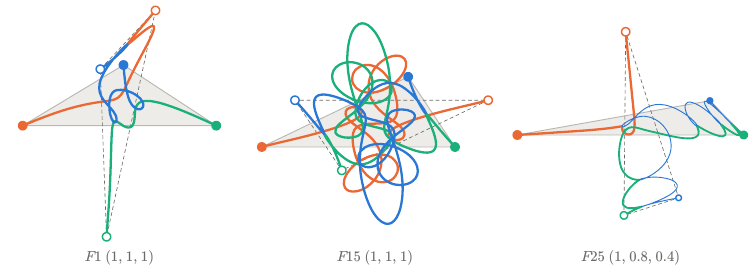}}
 \caption{Three periodic brake orbits of Li and Liao \cite{Li-Liao}: two for equal masses, and one for masses $1, 0.8, 0.4$. The bodies fall from rest at the shaded triangle and come to rest again at the dashed one. Heavier bodies are drawn with thicker paths.} 
 \label{brake1fig}
 \end{figure}
 
A brake orbit is periodic with period $T$ if and only if there are two distinct brake instants
separated in time from each other by the half-period  $T/2$.    
The   bodies then  shuttle back and forth between their corresponding brake configurations.  

To prepare  this  paper we  repeated and   refined some  previous  numerical experiments.    Among these earlier experiments are ones reported in  \cite{CherninEtAl,  HristovEtAl, Lehto, Li-Liao,  Myllari1, Myllari2,    Tanikawa1, Tanikawa2, Tanikawa3}.   
Our goal   is to alert our readers to  the beauty and mystery inherent in the freefall three-body problem,
to   report on a few new things learned,  and to pose or re-iterate some of  the open questions in the subject.
Finally, we would like to point out Sim\'o's early and seminal work on   brake orbits in the isosceles subproblem, both solo \cite{Simo_triple2}
and with Martinez \cite{Simo_triple1}  and his development and explanations  of numerical methods  when investigating the eight \cite{Simo1} that proved
to be  crucial for us
in the stability section.


\section{Dedication} 
RM:   Carles Sim\'o and I first met over the figure eight orbit. It was  in late December of 1999 in Illinois at a birthday conference for Don Saari.
We  have had many wonderful interactions together since. I remember several   
intense mornings 
  with   Carles in front of his terminal in the spring of 2008,    searching for periodic collision-free brake orbits for the equal mass three-body problem.
Carles' office was inside the   University of Barcelona which takes up an enormous
city block  in the center of Barcelona, tucked away in a smallish building in
one corner inside  the enormous interior courtyard of that University, surrounded by a small   manicured
jungle.    We did not find any such orbits.   Here, it is a pleasure to present a few 10,000s of such orbits   found by various people since.
Spending time with Carles afforded me the honor of absorbing  
some of the  wisdom he  has  built up   through  decades of careful numerical experiments with dynamical systems.
It is a great pleasure to dedicate this paper to Carles. 

IH: I have not met Carles Sim\'o in person, but we have been maintaining
correspondence via email since 2022. I have asked him questions regarding the
three-body problem. He has always been very obliging. His thoughtful replies were
invaluable to my understanding of choreographic periodic orbits, as well as to the
correct application of the Taylor series method. The high-accuracy numerical data
from his paper  \cite{Simo1}  served as a crucial benchmark for the software we use to compute
periodic orbits and analyze their linear stability. I am grateful to Carles for his aid and
his encouragement, and I am delighted to have been able to contribute to this paper.

 ST: I am a mathematician who is always drawn to beautiful pictures and experiments. I first read about the figure eight solution in graduate school, and much later RM pulled me into this subject. As an outsider I have had a lot to learn, and I often learn by doing. Carles' paper on the figure eight \cite{Simo1} was invaluable to me. It lays out the key parts of the story so clearly that comparing my numerics against his wonderful pictures was my first check that they were right (see the live version \href{https://stevejtrettel.github.io/three-body-brake-orbits/simo/}{here} \cite{repo}). I have not met Carles, but his attention to detail in calculations and illustrations is an inspiration, and I am happy to join in dedicating this paper to him.

 \section{Some history}  
 
 \begin{figure}

\centerline{\includegraphics{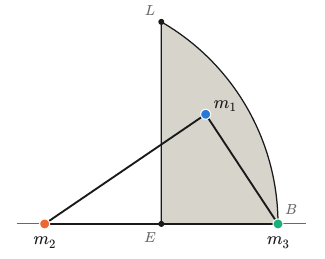}}
%
%
\caption{The Anosova domain (shaded). With $m_2$ and $m_3$ fixed at $(\mp\tfrac12, 0)$, every triangle, after relabeling and reflection, is similar to one with $m_1$ in the domain, so the domain is one-twelfth of the shape sphere. Its curved edge is the unit circle about $m_2$. Its corners are the Euler configuration $E$, the collision $B$ of $m_1$ with $m_3$, and the equilateral triangle $L$.}    
 \label{fig: Anosova1}
 \end{figure}
  
 In 1776 Lagrange  dropped an equilateral triangle and proved that the resulting brake orbit
 simply shrinks by scaling to triple collision,  equilateral all the way, and that this is true for all choice of masses.
  Earlier,  in 1772,  Euler exhibited  the same type of shrinking brake solution supported on the line.
 Precisely, Euler showed that if  the  three  masses are properly placed along  a line and dropped then they  shrink by scaling
 to total collision while maintaining the ratios between
 their distances   the whole time up to triple collision. 
 Figuring out the correct placement, so the  proper distance  ratios,  requires solving a quintic whose coefficients depend on the mass ratio.
 When all    three masses are equal the correct  Euler placement   is   simple:   place  one mass at the   midpoint of the segment formed by the other two.
 These earliest brake orbits form  the homothetic central solutions and they birthed  the study of central configurations. 

In the 1893  Meissel asserted (with no evidence) that if   masses   in the ratio of $3:4:5$ are
  placed at the vertices of a Pythagorean $3:4:5$ triangle, with mass $5$ placed at the vertex opposite the side of length $5$
  and so on, and  if this massive triangle is   dropped,  then the resulting freefall solution is  periodic.    Verifying Meissel's assertion became a  benchmark 
   problem for numerical computation known either as   the ``Pythagorean three-body problem'' or  ``Burrau's three-body problem''. (See 
  (\cite{Laughlin}).)   In 1967   
 Szebehely   and   team  proved Meissel  wrong using a computer. They showed
  that  the smaller of the two  masses eventually form  a binary pair which escapes to   infinity.   
They  also established,  by numerical search based on Newton-Raphson,  a periodic brake orbit not so far away.
Interestingly, their  periodic orbit suffers a binary collision at the half-period while the solo body has braked to a stop.
The   collision is  regularized a la Levi-Civita. 
  
   In  the same year as Szebehely's work,  Agekyan and  Anosova \cite{AA1, AA2}  initiated the statistical study of brake orbits using  computers.
 They introduced what became known as the `Anosova diagram' as a convenient domain
 from which to sample brake orbits.   See figure \ref{fig: Anosova1}.  We continue to use this 
 domain here.   The Anosova diagram is isomorphic to one-twelfth of the shape sphere 
 as we describe in section \ref{sec: shape sphere} below.  
 
In 1974  Ruiz \cite{Ruiz1, Ruiz2}  coined the term  brake orbit  in his PhD  thesis under Alan Weinstein.
 
 In 1978  Devaney \cite{Devaney} ported over   McGehee's blow-up  transformation  from the collinear to the planar  isosceles three-body problem.
 This established the existence of infinitely many distinct isosceles brake orbits ending in triple collision.
 In 1981 Simo  \cite{Simo_triple2}  extended   Devaney's analysis   to establish the existence
    infinitely many periodic isosceles brake orbits.   Like all periodic  isosceles orbits these  suffer binary   collisions.  
  In 2013 Nai-Chia Chen \cite{Chen2, Chen}   established the existence of six distinct  infinite families of periodic brake orbits. 
 
 In  2007 and 2008 a number of researchers including Lehto,   Kotiranta, Valtonen, Hein\"am\"aki,  Mikkola, Chernin, Myll\"ari, Martynova,  and  Orlov  began  extending the work of Agekyan and  Anosova.
They compiled  statistics and pictures through  numerical experiments that we   continue here.  See for example \cite{Lehto, Myllari1}. ZZZ
 
 Nia-Chia Chen (unpublished) discovered the  first collision-free periodic 
  brake  orbit  that  we are aware of in 2011 or  2012 using the software   Mathematica   to direct  numerical searches.    Danya Rose \cite{Rose}  
  rediscovered a number of these in  his thesis.
 These are  the orbits in Rose's  ``bestiary'' whose symbol sequence as defined by   Rose
 (see p. 56)  contains an F (for Freefall) and but  no B  (for binary collision).
  In 2018  Li and Liao \cite{Li-Liao}  found 100s of such orbits.  In 2024  IH and his team  uncovered  and  surveyed   over 12,000  such   
   orbits \cite{HristovEtAl}.   They depicted the  initial conditions of these orbits  in figure \ref{space of orbits}
   redrawn from their data and explained in the next section.    
   
   \section{Guiding Pictures}
  
When   the three  mass values are fixed,  we  can account for  all possible brake orbit types 
by  fixing  the placements  of two of our  three masses    and  then  letting the placement of the third   vary over the rest of the plane.   That this process  accounts for all the possible variety of brake orbit types follows
from the invariance of Newton's equations under the Galilean group and a scaling symmetry as  recalled   in section \ref{sec: shape sphere}. 

We will place mass 2 at $(x,y) = (-1/2, 0)$, mass 3 at $(x, y) = (+1/2, 0)$ and let the location of mass 1 be the variable point.  
 We call the resulting plane of initial conditons for brake orbits the ``Anosova plane''.  When all three masses are equal,
the three-body problem admits the addtional symmetry of permutations of masses.  This finite symmetry allows us
to further cut down the   exploration space from the Anosova plane to the  Anosova domain $A$
which is  the curvilinear triangle indicated in figure \ref{fig: Anosova1} (see the live version \href{https://stevejtrettel.github.io/three-body-brake-orbits/anosova/}{here} \cite{repo}). 
   
 We record  here pictures which summarize  the  results we obtained by   repeating various  numerical experiments.
Most of  the pictures of this section are done for the   equal  mass case and drawn in the   Anosova domain.

  \subsection{Periodic orbits}
\begin{figure}
  \centerline{\includegraphics{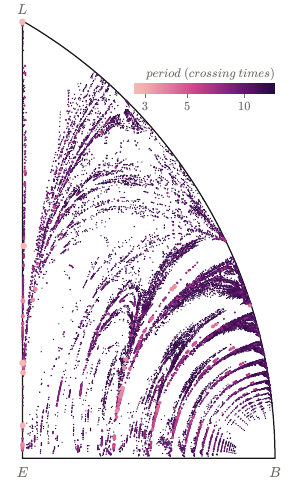}}
 \caption{Initial conditions leading to periodic collision-free   periodic brake orbits with equal masses
 as found in   \cite{HristovEtAl}} 
 \label{space of orbits}
 \end{figure}

 Here we repeat the experiments from \cite{HristovEtAl}. 
 Figure \ref{space of orbits}  depicts 24,582 points in the   Anosova domain whose corresponding
  brake orbits are  periodic. 

 \subsection{Escape: Julia sets}
 
\begin{figure}
  \centerline{\includegraphics{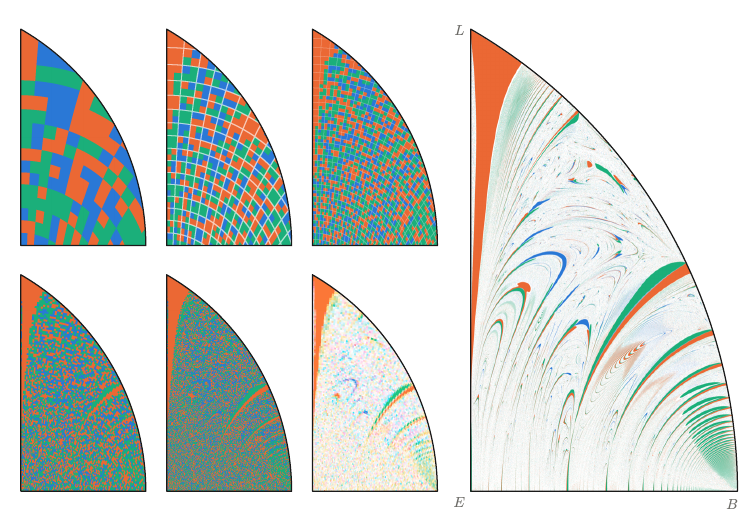}}
 \caption{Escape for equal masses on the Anosova domain: each start is colored by the body that escapes (1 blue, 2 orange, 3 green). The first five panels sample the domain more and more finely, and the picture changes completely at each step. The sixth computes many orbits in each cell and averages the resulting color, showing white where all possible escapes are equally likely. Right: a high resolution plot of regions of coherent escape (color) and chaos (white).} 
 \label{Julia}
 \end{figure}

 Here we repeat and refine the experiments from Lehto et al  \cite{Lehto}.   
 Periodic brake orbits are rare.  Numerical indicate that almost all brake orbits appear to lead to unbounded orbits.
 These escape orbits are all of hyperbolic-elliptic type:  two of the masses form a tight binary whose center of mass diverges
 from the lone third body at an asymptotically linear rate.   We color regions of the Anosova region  according
 to the color of the escaping  third body  so as to define a  three-colored Julia set.  Figure \ref{Julia} depicts this Julia set.  

 \subsection{Syzygy type and Cylinder sets}
 \label{ss: syz}
 Here we repeat and refine the experiments initiated by  Myllari et al \cite{Myllari1, Myllari2} and continued  by
  Tanikawa et al \cite{Tanikawa1}.   
  
\begin{figure}[H]
  \centerline{\includegraphics{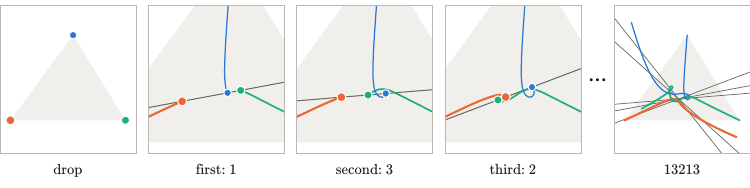}}
  \caption{Reading a syzygy sequence off an orbit. A brake orbit of Li and Liao \cite{Li-Liao} is dropped from rest (left). At each syzygy the three bodies are collinear, and we record the body in the middle: 1 (blue, the lightest), 3 (green) or 2 (orange, the heaviest). Right: the whole half period, whose word is $13213$.}
  \label{fig: syz row}
\end{figure}

 Every collision-free brake orbit   suffers infinitely many collinear instants or ``syzygies'' according to
 theorems of RM \cite{Mont_Infinitely, Mont_All_But}. These syzygies
 come in three flavors,  depending on the label of the body in between the other two  at collinearity.  List the   types  in order of appearance
 to  get an infinite sequence in the letters $1, 2$ and $3$ associated to the orbit.  
 This sequence is the orbits {\it syzygy sequence}.  Figure \ref{fig: syz row} reads off the first five letters of one such sequence, $13213$.  Thus we associate to each point of the Anosova region whose orbit is  collision-free   an infinite
 sequence in these three letters.  

\begin{figure}[ht]
  \centerline{\includegraphics{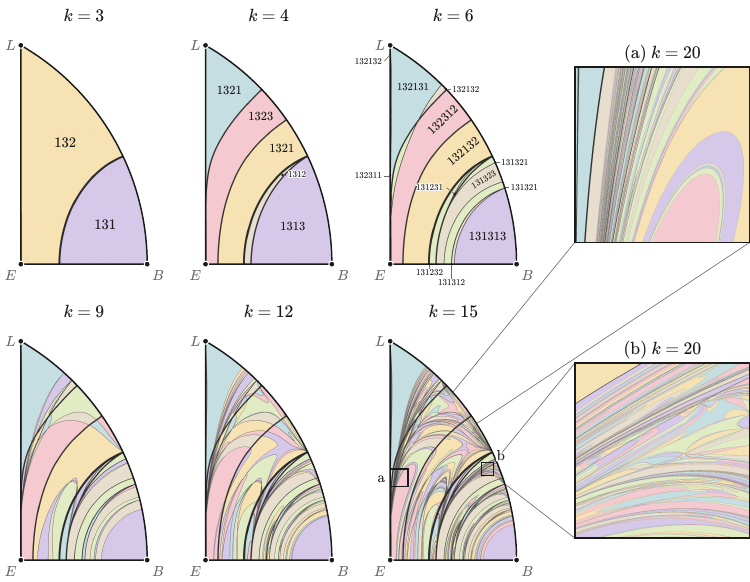}}
  \caption{The cylinder sets on the Anosova domain for $k = 3, 4, 6$ (top) and $k = 9, 12, 15$ (bottom): the starts in one set share their first $k$ syzygies. As $k$ grows, the sets become more numerous and thinner. Right: the two boxes on the $k = 15$ panel, magnified, at $k = 20$. Colors only separate neighbouring sets.}
  \label{fig: cyl sets}
\end{figure}

Truncate a syzygy  sequence  at   the first $k$ letters to get  a  word of length $k$ in the three letters.  The set of
all points in the Anosova plane whose truncated sequence at $k$ agrees forms an open domain:   the set of
all brake initial conditons whose corresponding orbits have the  given length $k$ syzygy sequence upon truncation to   length $k$.    
  We call these  open sets $k$-cylinder sets following \cite{Tanikawa1}. 
 Figure \ref{fig: cyl sets} depicts the $k$-cylinder sets for $k = 3, 4, 6, 9, 12$ and $15$, with two small windows magnified at $k = 20$ (see the live version \href{https://stevejtrettel.github.io/three-body-brake-orbits/syzygy/}{here} \cite{repo}).

 \section{Questions}
 
 The following   questions  arise upon reading the earlier papers, doing the numerical   experiments
 and viewing the pictures.  They help us to structure the rest of the paper.
 We give  partial answers and make some speculations  in subsequent sections.
 
\begin{question} 
Are there infinitely many periodic non-collision brake orbits for the equal mass three-body problem?
 \end{question}
 
 Probably. See section \ref{s: counting}.

\begin{question}  
 Is every periodic brake orbit linearly unstable?
\end{question}

No, not if we allow   unequal masses. See section \ref{sec: stable}. 

\vskip 1cm

\begin{question}  
Are there  bounded  aperiodic  brake orbits? 
\end{question}

 Yes.  See the KAM considerations as detailed in section \ref{sec: stable}.  
These are   quasiperiodic brake orbits.  Such an orbit has  a single brake instant, then repeatedly returns
 close to its brake configuration, almost but not quite stopping on each close return.

\begin{question} 
Does the subset  of hyperbolically escaping brake orbits have full  measure within   the Anosova plane?  
\end{question}

Almost certainly  no, due to KAM considerations  when     mass ratios admit a linearly stable periodic orbit.
See section \ref{sec: stable}.  Probably yes, when the masses are equal.  

\begin{question} 
Is the closure of the points in the Anosova plane  which represent  periodic orbits  a set of positive Hausdorff measure?
\end{question} 

Who knows?  But   pictures indicate  ``yes'' .

 \begin{question}  Does every
 cylinder set from generation $k$ give birth to at least two new cylinder sets in the
 next generation?
 \end{question}
 
 Probably.

\section{The Shape Sphere and the Anosova Plane}
\label{sec: shape sphere}
 Newton's three-body equations admit  the Galilean group and a scaling group as symmetries.
 Specifically, let $q(t) =   (q_1 (t), q_2 (t), q_3 (t))$ with   $q_a (t) \in \R^2$ be any solution to Newton's  three-body equations.
 Let $R: \R^2 \to \R^2$ be any isometry of the Euclidea plane.   
Then   $R q(t) := (R q_1 (t), R q_2 (t), R q_3 (t))$ is also a solution. 
Also  if   $\lambda \ne 0$ is a scalar then    $\lambda q (\lambda ^{-3/2} t)$ is  also a solution.  
These transformations take brake orbits to brake orbits, perserving their syzygy sequences and
the property of being   collision-free.  

We can specify a   brake orbit $q(t)$ by its initial brake configuration $q(0)$ at the brake instant $t=0$. 
All the statistics and properties discussed here:  syzygy sequence, periodicity, collision types, escape type,  etc,  are identical for the orbit encoded by $q(0)$ and  that encoded by its transform
  $\lambda R q(0)$ with $\lambda, R$ as   above.   (However the time intervals between syzygies or collisions are  scaled by $\lambda^{3/2}$ when 
relating the two brake orbits.)   The  two initial dropped triangles are {\it similar} in the sense
of Euclidean geometry.     
 {\bf  It follows that all   meaningful statistics  attached  to the orbit of a dropped triangle
  depend only of the similarity class of that triangle.}   As we recall in the
  next subsection, the moduli space of these similarity classes naturally forms the upper hemisphere of
  the shape sphere.  
  
  \subsection{Shape Sphere} 
  \begin{figure}[ht]
\centerline{\includegraphics{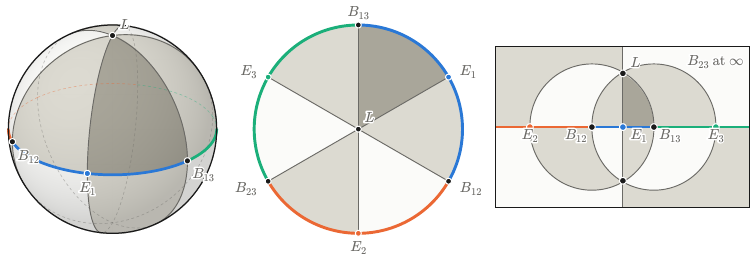}}
  \caption{Three pictures of the space of triangle shapes. Left: the shape sphere. The equator is the collinear triangles, colored by the body in the middle, with the binary collisions $B_{ij}$ and Euler points $E_i$ on it; the equilateral triangle $L$ is at the pole. The equator and the three isosceles circles through $L$ cut the sphere into twelve copies of the Anosova domain (dark). Middle: the upper hemisphere flattened to a disc (equal-area), as drawn in the rest of the paper. Right: the Anosova plane, the stereographic projection of the sphere from $B_{23}$.}
\label{fig: ss}
\end{figure}

 The moduli space of   similarity classes of planar triangles is   the   quotient space of   the space of labelled triangles, i.e. brake initial conditions $q(0)$, by    the action of the group of isometries and scalings.    (Omit the triple collision triangles to get a good quotient.) 
 Insist that the isometries $R$ are orientation-preserving when forming the quotient and 
 we get a bigger quotient space, one whose points are   oriented similarity classes of triangles. 
  It is well-known \cite{shape_sphere,  remarkable}  that this bigger
quotient space  is a two-sphere known as  the   shape sphere. 
 The equator of this  sphere represents all  the collinear triangles.   The  reflections which we omitted from the group in forming
 the big quotient now act on the sphere, preserving the property of being collinear.
 Each reflection acts identically on the shape sphere, namely by   reflecting about this collinear equator.
 It follows that the moduli space of similarity classes is the  quotient of shape  sphere by this reflection about its equator.
   This last quotient can be identified with the upper (or lower)  hemisphere.  
 
The collinear equator   has three   points which we've marked with  B  for `binary collision', 
with one binary collision point for each type of binary collision: 1-2, 2-3, or 3-1.   Half-way between two binary collision points
are points marked E for `Euler'.  The E points   represent  collinear
configurations where one of the two  masses is  the midpoint of the segment defined by  the other two.  When
all three masses are equal the E points are the Euler central configurations.   The North and South poles of the sphere
represent equilateral triangles.       We have marked the North pole `L' for
`Lagrange' as it corresponds to the Lagrange central configuration.

\begin{figure}[ht]
  \centerline{\includegraphics{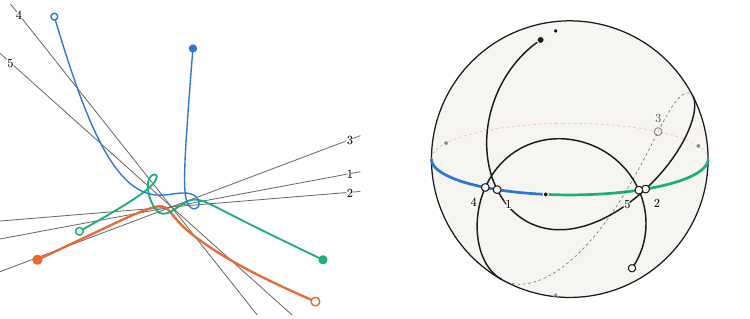}}
  \caption{The orbit of Figure~\ref{fig: syz row} seen two ways: in the plane, with its syzygy lines numbered in order (left), and as a curve on the shape sphere (right). Each syzygy is a crossing of the equator, on the arc of the body in the middle, so the word $13213$ can be read off the sphere.}
  \label{fig: orbit shape}
\end{figure}

 A brake orbit traces a curve on the shape sphere, as in Figure \ref{fig: orbit shape}. At each syzygy the curve crosses the collinear equator. The equator is cut by the three binary collision points into three arcs, one for each body in the middle, the arc of body $i$ containing $E_i$. So the syzygy sequence can be read off the sphere as the sequence of arcs the curve crosses.

\subsection{Anosova plane as the stereo  image of the shape sphere}  The Anosova plane provides
a parameterization of the shape sphere - the moduli space of  oriented similarity classes of triangles. 
Identify the plane  $\R^2$  with the complex numbers $\C$ by sending $(x, y)$ to $x+ iy$.  To form the Anosova plane  
 place two  vertices of our  triangle (to be dropped) on the x axis
a unit distance apart,   at the points $z= -1/2$ and $z = +1/2$.  Place the remaining vertex at any point $z = x+ iy$  in the plane. 
As the variable remaining point $z$ ranges  over $\C$  the    triangles whose three  vertices are $q(0) =  (-1/2, 1/2, z )$  exhausts all oriented similarity classes of triangles, save one. 

 In this representation the $x$-axis corresponds to the equator of the 
shape sphere and  the reflection about the equator is conjugation $z \mapsto \bar z$ in the Anosova plane.  Setting the variable point to  $z = -1/2$ or to  $z = +1/2$  correspond to  two of the three binary collision points $B$.   What happened to the   third binary collision point?   As $z \to \infty$ the  points $-1/2$ and $+1/2$
  appear closer and closer together as viewed from any panel holding the entire triangle. 
  The point at infinity,  $z = \infty$,  is   the missing binary collision point.    This suggests that the Anosova plane representation is
  a kind of   stereographic coordinate on the shape sphere, one 
where the `lighthouse point' from which  to project  the sphere  $\S^2 \subset \R^3$ onto the plane corresponds to this  third `missing' binary collision point.

Indeed, let us think of the shape sphere as the Riemann sphere $ \C \bP ^1$. 
Apply  formulae (23) and (24)  from   \cite{shape_sphere}   to the triangle
with vertices   $(q_1, q_2, q_3) = (1/2, -1/2, z)$,  taking  all masses to be   $1$. 
 Then, the maps there yield a map  from the Anosova $z$-plane to the shape sphere given by 
  $$z \mapsto [1, \sqrt{3 } z] =[Z_1, Z_2]$$ where we use homogenous coordinates $[Z_1, Z_2]$ for the shape sphere
 as described in the reference.   
 (The  $Z_i$ themselves are the normalized Jacobi vectors of formula (23).)
 Up to scale, this map represents inverse of a stereographic projection from the sphere to the plane. 
 
 \subsection{Permutation symmetry and Anosova Domain} 
When the masses are equal, the freefall problem admits an additional  particle labelling symmetry.  
Permuting the mass labels $1,2,3$ of the vertices
of an equal mass freefall solution $q(t) =(q_1 (t), q_2 (t), q_3 (t))$ yields another such solution.   Together with the reflection, this  group of particle labellings
(the symmetric group on three letters) generates  a group of order 12  which acts on the shape sphere with
fundamental domain $1/12$ of the sphere.  This order $12$ group is the same group used to understand the figure eight orbit
in \cite{remarkable}. Marchal calls it `the $P_{12}$ group''.
 
 A   fundamental domain for this order $12$ group is the  spherical triangle with vertices $L, B, E$
from figure \ref{fig: ss}. This spherical triangle then realizes the moduli space of unlabelled triangles:  triangles with unlabelled vertices
taken  modulo rotation, reflection, translation and scaling.
 The Anosova domain of figure \ref{fig: Anosova1}   is the image  of this fundamental domain under  stereo projection map.  (See also figure \ref{fig: ss}.)
  
  \subsection{Hill Boundary, shape space,  and constant energy visualizations}
\begin{figure}
   \includegraphics[width=6cm]{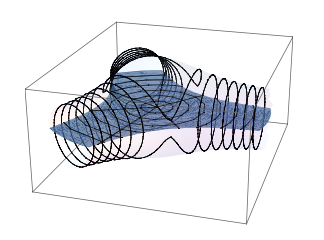}
 \caption{The Hill boundary as it appears in shape space. Its interior is the Hill region.  The indicated plane is the set of collinear states
 viewed in shape space. Figure courtesy of Rick Moeckel.}  
 \label{fig: Hill bdry}
\end{figure}

 Instead of the shape sphere or Anosova plane we could use the projection of the  Hill boundary  to shape space  in order to  parameterize brake orbits.
  Figure \ref{fig: Hill bdry} depicts   this projected  Hill boundary for the equal mass case.  

  Using the scaling symmetry we may rescale any brake orbit so as  to have any constant negative  energy $E$, say  $E =-1$.  
  Now $E(q,v) = K(v) - U(q)$ where $K(v) \ge 0$ is kinetic energy and $U(q) > 0$ is the {\it negative} of the potential energy.
   It follows that points $(q,v)$ of phase space   having  $E(q,v) =-1$
   must project, under the projection $(q,v) \mapsto q$  which ignores velocities, to
    lie in the   region $\{q:  U(q) \ge 1 \}$ which is known as  the {\it  Hill region}  for energy $E=-1$ and whose boundary  
   $\{ q: U(q) = 1 \}$  is called  the Hill boundary.  The Hill boundary is also called  the zero-velocity hypersurface 
  a  phase point $q,v)$having energy $E(q,v)=-1$ projects to a point $q$  on  the   Hill boundary if and only if $K(v) =0$
   which means that  all three bodies have  velocity zero.  In other words,   solution curves whose energy is $-1$
   and which begin on the    Hill boundary
   are precisely   energy  $E=-1$ brake orbits whose brake instant is $t =0$.

The figure \ref{fig: Hill bdry} depicts  the Hill boundary projected into  {\it shape space}.
Shape space is  the quotient of configuration space (the space of $q(0)$'s) by orientation-preserving isometries and  scalings, and  is the same thing as the moduli space of {\it oriented congruence class} of labelled triangles.   Shape space is homeomorphic to $\R^3$.  Explicit quadratic maps from the usual configuration
space to shape space are recorded in \cite{remarkable, shape_sphere}.
    
Take any collision-free configuration $q$.  We can radially project $q$ onto the Hill boundary by scaling it by $\lambda = U(q)$
and sending $q \mapsto \lambda q$.  
This is because $U$ is homogenous of degree $-1$, so that $U(\lambda q) = \frac{1}{\lambda} U(q) =1$ when $\lambda = U(q)$.
A convenient way to parameterize the Hill boundary is then to use the Anosova plane and this scaling trick.
Thus form  $q = (-1/2, 1/2, z)$ with $z \ne -1/2, 1/2, \infty$ 
and   scale $q$   by $\lambda = U(-1/2, 1/2, z)$. The resulting configurations, when projected to the shape space,
parameterize  the entire projected Hill boundary.    {\it We have found numerically that using this rescaled  parameterization of
brake initial conditions to generate brake orbits  behaves better than what we find when  we  use the original unscaled Anosova parameterization
to generate the orbits.}

 \section{Syzygies} 
Recall (subsection \ref{ss: syz} above) that a syzygy is a collinear instant along a solution.
  Every solution having  negative energy and zero angular momentum
has  syzygies \cite{Mont_Infinitely, Mont_All_But}, so all   freefall solutions have syzygyies.  Here,  we count binary  
and also triple collisions   as syzygies, but do be aware: we stop a brake orbit upon triple collision. 
 
\begin{figure}[ht]
  \centerline{\includegraphics{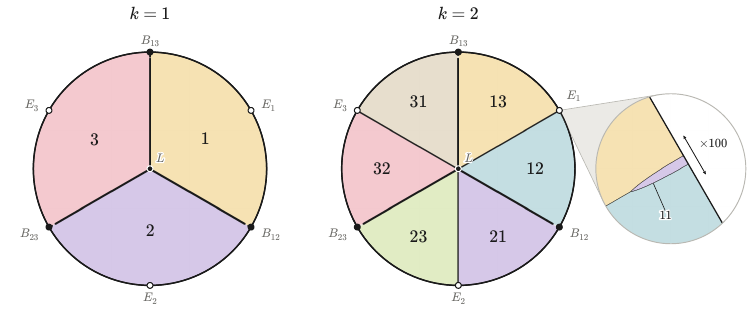}}
  \caption{The cylinder sets for equal masses on the hemisphere disc of Figure~\ref{fig: ss}: by the first syzygy (left) and by the first two (middle). At each Euler point there is also a set too thin to see at this scale, $11$ at $E_1$ (and by symmetry $22$ at $E_2$, $33$ at $E_3$). The magnifier shows it near $E_1$, stretched about $100$ times more along the rim than toward the centre (arrow).}
  \label{fig: syz discs}
\end{figure}

 Non-collision sygygy   come in three types
 labelled 1, 2 and 3 according to the label of the body in between the other two at syzygy.  
  Identify the upper hemisphere of the shape sphere with brake initial conditions as just described.
Mark points of the hemisphere according to   the  type of first-occuring syzygy for the corresponding freefall solution.
 If the masses are equal we get the left picture of Figure \ref{fig: syz discs}. 
 
 We draw the upper hemisphere as a disc by the equal-area projection from above its pole, as in the middle picture of Figure \ref{fig: ss}, with $B_{13}$ at the top; regions of the disc then have the same relative areas as on the sphere. The center point represents the Lagrange equilateral point whose
freefall solution is the famous Lagrange solution where that triangle  
 shrinks by homothety to triple collision.  This center point is marked $L$.
 Associated to there only being one such point is the fact that  the Lagrange solution is the unique freefall  orbit (modulo symmetries) ending at triple collision upon1st syzygy.   See \cite{Mont_All_But}. 
 
   The three rays emanating from $L$ in Figure \ref{fig: syz discs} (left) indicate  freefall initial  solution whose  first syzygy is a binary collision.
For example, the ray separating sector $1$ and $3$ consists of points whose first syzygy is a collision between $1$ and $3$.
  These three  rays coincide with the space of  acute isosceles triangles on the shape sphere.
The validity of the left picture of Figure \ref{fig: syz discs}
 follows from the  affirmative answer to a question that   RM posed on MathOverflow \cite{MOverflow} 16  years ago.
Let $r_{ab}$ denote the distance between mass $a$ and mass $b$. 
Suppose that  we initiate freefall  in the domain $r_{12} < r_{23} < r_{31}$ for the equal mass problem.
The MathOverflow question asks:  
do we   remain in this  domain {\it up to first syzygy}?   M. Quaschner \cite{Quaschner} and collaborators recently answered this question affirmatively
  with some help from an AI, thus validating the picture.  
   
All   freefall solutions   {\it except for the Lagrange solution}
 continue beyond  their first syzygy.   To continue solutions intersecting  the binary collision rays at first syzygy  use  Levi-Civita regularization.   All these  continued solutions    encounter a second  syzygy.   (Indeed RM proved that
all negative energy  zero angular momentum solutions which do not end in  triple collision suffer  infinitely many
syzygies. ) 

Mark  points of the hemisphere according to their 1st,  then their 2nd arising syzygy types to 
get the middle picture of Figure \ref{fig: syz discs} indicating   $k=2$ cylinder sets, of the division of the hemisphere from the perspective of the  ``2nd syzygy map'':  
The three new radial segments represent obtuse isosceles triangles. For example, the segment separating $13$ and $12$ 
indicates points lying on the obtuse isosceles triangle whose vertex is $1$.  These dropped triangles have   first syzygy   a $1$
followed by -- for most of them --  a binary collision of $2$ and $3$.    The points where these segments intersect the bounding circle (collinear triangles) represent the three collinear Euler points: configurations in which one mass is placed at the midpoint of
the segment formed by the other two.   For example, the   segment separating $13$ from $12$ hits the bounding circle
at the point $E_1$, the Euler point in which mass $1$ is at the midpoint of the segment formed by $2$ and $3$.
The cylinder set $11$ is a sliver at $E_1$, too thin to see on the disc; by symmetry there are slivers $22$ at $E_2$ and $33$ at $E_3$. The right picture of Figure \ref{fig: syz discs} magnifies the sliver at $E_1$, stretching it about $100$ times more along the rim than toward the centre.


 \subsection{Collisions as seen in the diagram}
 \label{subsec: collision syz} 
At level $1$ we saw in figure \ref{fig: syz discs} that the cylinder sets  $1, 2, 3$ come  together at the Lagrange
  point $L$ whose orbit ends in triple collision at 1st syzygy.  These $1$-cylinder sets are separated from each other by
 the binary collision curves $B_{12},  B_{23}$ and $B_{31}$ -radial lines in the picture --
 and these binary collision curves also intersect at $L$.
 
 More generally,  $\sigma$ be a word of length $k$  in $1,2,3$ whose
 corresponding syzygy set is non-empty. Then, if $i \ne j$ we can form the two words
 $\sigma i,  \sigma j$ of length $k+1$.  Suppose neither $k+1$- cylinder set is empty.  Then they   share a common
 boundary curve (typically not their whole boundary) whose points represent brake orbits
 whose first $k$ syzygies tick off the word $\sigma$ and whose $k+1$st syzygy is a binary collision 
 bettween bodies $i$ and $j$. Let's assign the points of this dividing arc the symbol sequence $\sigma B_{ij}$. 
 
It may happen that three $k+1$ cylinder sets $\sigma 1, \sigma 2, \sigma 3$ come together at a point in the interior of the hemisphere,
 this point lying in the $k$-cylinder set for $\sigma$.   If so, that coming-together point represents a triple collision brake orbit, one whose first $k$ syzygies tick off $\sigma$
 and whose $k+1$ syzygy is   triple collision.  For example, take $\sigma$ to be the empty sequence of length
 $0$.  
 When this happens, the three binary collision curves labelled $\sigma B_{12},  \sigma B_{23}$
 and $\sigma B_{31}$ which separate the $\sigma i$  intersect at this same triple collision point, a point to which we assign the symbol $\sigma T$.

 \begin{question} Define the $k$th brake-to-syzygy map $F_k$  to be the map  sending non-collinear positively oriented brake initial conditions   to their $k$-th syzygy, viewed as a point in the collinear plane lying in shape space. Take as domain of $F_k$ either the upper hemisphere of the shape sphere or the upper part
 of the Hill boundary. 
 The map is,  apriori,  only defined for those brake configurations whose orbits do not  suffer triple collisions in their first $k-1$ syzygies.
 Extend the map to each   deleted triple collision point $p$ by setting $F_j (p) = 0$,   the   triple collision point for $j \ge k$.   Is this extended map
   continuous at all these (earlier)  triple collision points $p$?   
 \end{question}
 
\begin{figure}[H]
  \centering
  \includegraphics[width=0.5\textwidth]{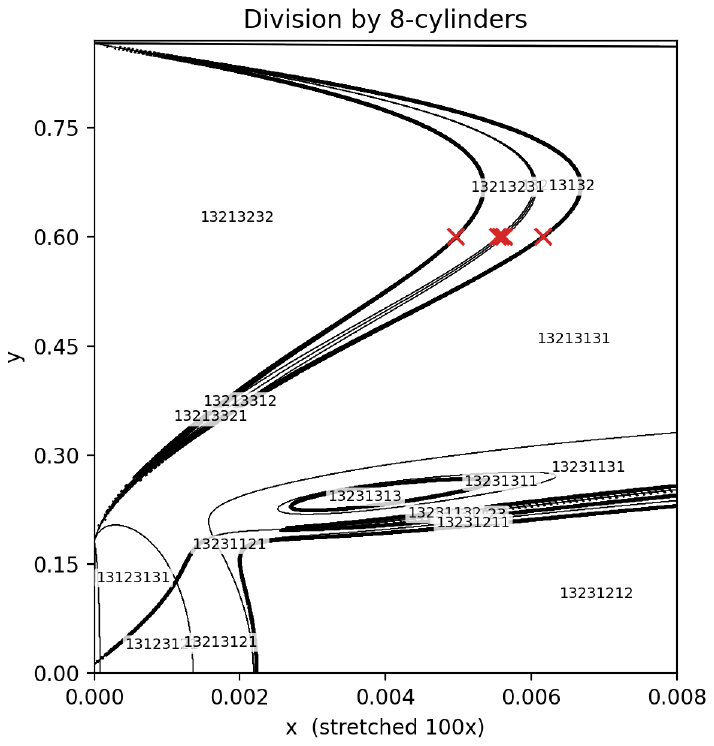}
  \caption{The $k=8$ cylinder sets near the point $p = 1T$ at about the point $.2$ on the y-axis which is sent to triple collision
  upon 2nd syzygy.  }
  \label{fig: kth b-to-s}
\end{figure}

 Pictures obtained from numerical integrations suggest that not only are  these extended maps $F_k$   continuous at  triple collision
 points but  that they are differentiable.     Moreover if $p$ is such a point and is isosceles, so that   $F_j (p) = 0$  for say $j = i_0, i_0 +1, \ldots k$
 while $F_{i_0 -1} (p) \ne 0$ 
 then it appears that the derivatives of these $F_j$ at $p$ are related to $dF_{i_0}(p)$ in some simple way.
 For example it seems that $dF_{i_0 +1} (p) = R \circ dF_{i_0} (p)$ where, $R$ is the reflection  $(x,y) \mapsto (x, -y)$ 
 in coordinates such that the $y$-axes is the isosceles locus.   
 Such a relation would   account for the fact that  multiple binary collision curves  come in to such a  $p$, a new such curve
 arising at each iteration, but that each   curve is   tangent at $p$ to one of  two lines. 
 See figure \ref{fig: kth b-to-s} where $p = 1T$ is at about $.2$ on the axis and $i_0 = 2$ and $k=8$.
 One of these two lines is pointing downward and is tangent to the curve $1 B_{13}$ which arises at $k=2$ and  separates the $11$ and $13$ cylinder sets.
 The other line arises is tangent to  a new binary collision curve   appearing at $k =3$.
 It appears that each new iteration brings in another new binary collision curve, all of them tangent to this curve arising at $k=3$. The two
 lines appear to be be related by   the reflection $R$.

\section{Unequal masses}   

When the masses are all distinct,   no symmetry   reduces our sampling of   brake orbits from the full  hemisphere of shape space, to the Anosova domain,
which is one-sixth of the hemisphere.  
Here we redo our depictions of the Julia set and cylinder sets, drawing them on
the hemisphere after projecting it onto the disc. \green{For unequal masses we use the mass-weighted shape sphere \cite{shape_sphere}, drawn as before by the equal-area projection of its upper hemisphere with $B_{13}$ at the top; the equilateral point $L$ is then no longer the pole, and lies off the centre of the disc.}

\begin{figure}[p]
  \centerline{\includegraphics{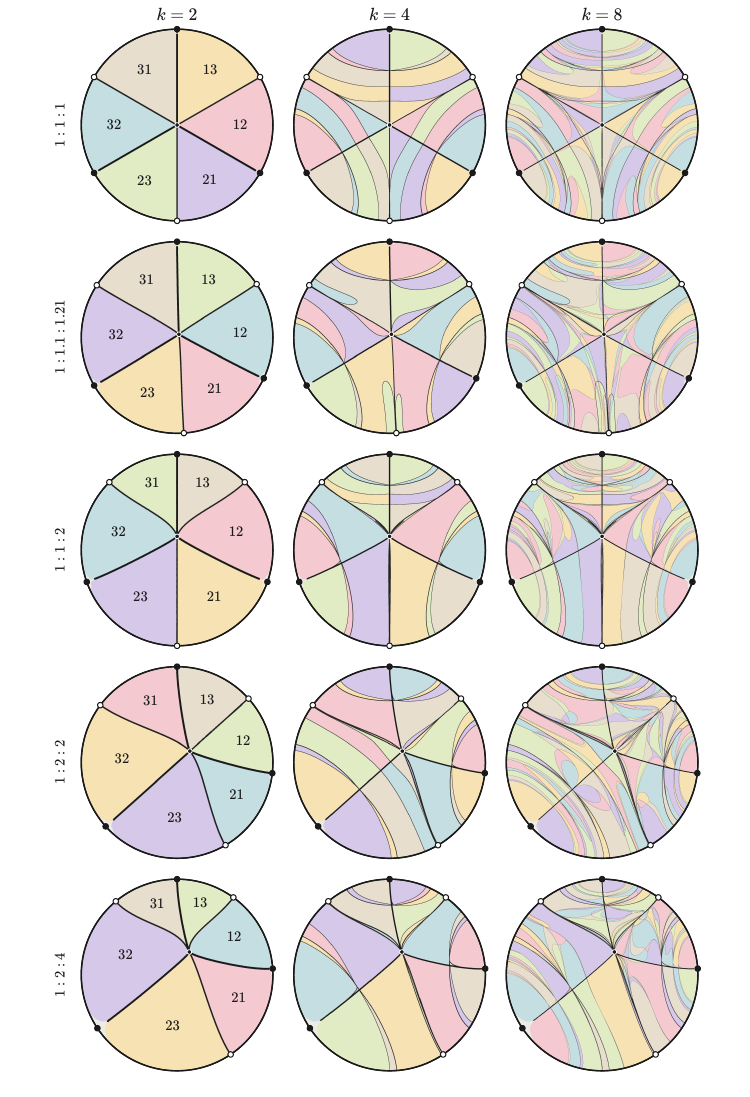}}
  \caption{Cylinder sets for unequal masses at $k = 2, 4, 8$ (columns), one row per mass ratio, each on the hemisphere disc for those masses. The bodies are named by mass: 1 the lightest, 3 the next, 2 the heaviest. As the masses grow apart, the equilateral point $L$, where the six sets of $k = 2$ meet, moves off the centre.}
  \label{fig: mass cyl}
\end{figure}

\begin{figure}[ht]
  \centerline{\includegraphics{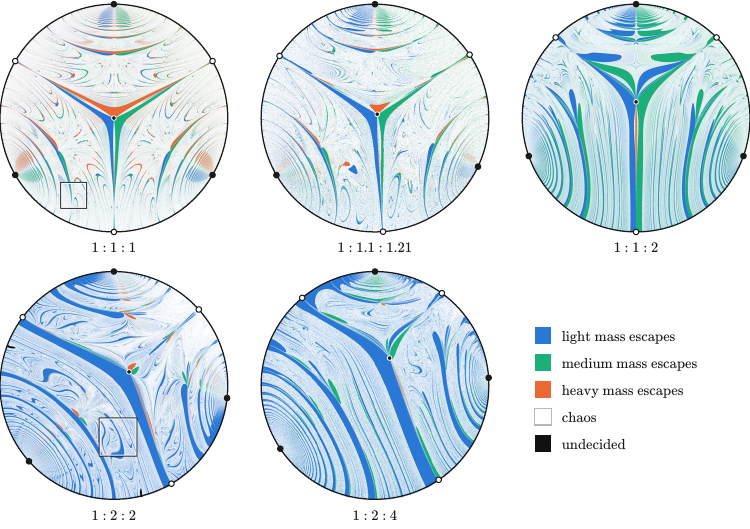}}
  \caption{Escape for the five mass ratios of Figure~\ref{fig: mass cyl}, on the same discs: each start is colored by the mass that escapes, and white where the motion is chaotic. The boxes on the $1:1:1$ and $1:2:2$ discs are magnified in Figure~\ref{fig: escape zoom}.}
  \label{fig: mass escape}
\end{figure}

\begin{figure}[H]
  \centerline{\includegraphics{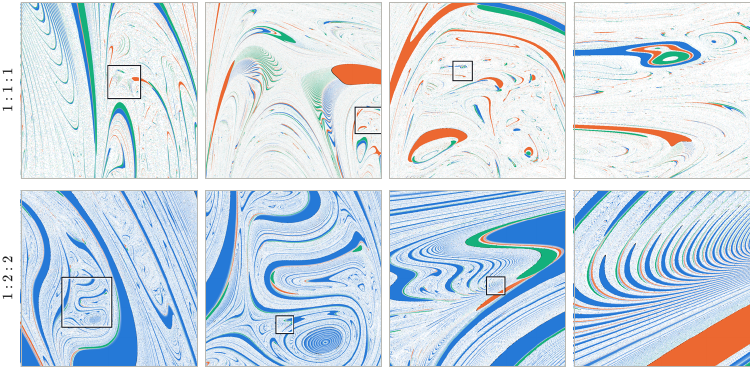}}
  \caption{Zooming into the escape discs of Figure~\ref{fig: mass escape}, for equal masses (top) and $1:2:2$ (bottom). The first panel is the box drawn on the disc, and each panel after it magnifies the box in the one before. The last panels are about $1/2600$ (top) and $1/1800$ (bottom) of the disc's width.}
  \label{fig: escape zoom}
\end{figure}

\section{Counting periodic orbits} 
\label{s: counting}
Let  $N(k)$ be the number of  
 periodic non-collision brake  orbits  having $k$ syzygies per half period and  arising from the 
 initial conditions taken from the Anosova domain in the equal mass case.
The following table is derived from data described in  \cite{HristovEtAl} : 
 \begin{table}[H]
\centering
\small
\setlength{\tabcolsep}{4pt}
\begin{tabular}{r|rrrrrrrrrrrrr}
\hline
$k$    &   5 &   6 &   7 &   8 &   9 &  10 &  11 &   12 &   13 &   14 &   15 &   16 &  17 \\
$N(k)$ &   2 &   1 &   7 &   2 &  12 &  12 &  13 &   24 &   34 &   65 &   62 &  118 & 126 \\
\hline
$k$    &  18 &  19 &  20 &  21 &  22 &  23 &  24 &   25 &   26 &   27 &   28 &   29 &  30 \\
$N(k)$ & 206 & 261 & 302 & 525 & 427 & 828 & 778 & 1275 & 1056 & 1706 & 1376 & 1401 & 710 \\
\hline
\end{tabular}
\caption{Number $N(k)$ of orbits of period $k$.}
\label{tab:orbitcount}
\end{table}
$$  $$
Table \ref{tab:orbitcount} suggests that  $N(k)$ grows  exponentially with $k$ roughly according to  $N (k + 1) \cong 1.4N(k)$.
This  evidence certainly  suggests that the number of periodic non-collision brake orbits (modulo symmetries) is infinite.
\begin{remark}
The numbers $N(k)$ for $k \ge 28$ from the table   almost certainly underestimate  the true number $N(k)$
The fall-off in growth  of  estimated $N(k)$ versus   what we believe is  the true $N(k)$'s for $k$  beyond  $k =  28$ 
is likely   due  to the fact that a  period cut-off had to be  imposed in
the  numerical search for periodic orbits.  Our cut-off was  $T^*=14.52$ where time  $T^*$ is normalized by dividing by the `crossing number' so 
as to make it energy (or scale) independent.  See the appendix for the definition of crossing number. It is not the number of syzygies per  orbit!
  Numerical  experiments indicate  that the period $T^*$   the number of syzygies per period do satisfy an approximately linear relationship. 
 \end{remark} 

\begin{remark} All the orbits in this data base pass  within $.01$ of binary collision.  Taking the minimum passage, and then the average
of these minima yields an approach to within  $10^{-7}$ of binary collision.
\end{remark}   

The results of   statistically fitting the data of  to  an  exponential growth model   $N(k) = A e^{b k}$
are summarized in the next table, table \ref{tab:orbitcountmodel}.   One makes a logarithmic plot of
the data and performs a least mean squares fit for the coefficients $A$ and $b$. 
The last column $R^2$ of the table refers to the `coefficient of determination', standard in least means square fit
statistics, for  measuring the error between the fitted model
and the data.
\begin{table}[H]
\centering
\small
\setlength{\tabcolsep}{4pt}
\begin{tabular}{r|rlrlrlr}
\hline
Data ($k = 5, \ldots, 27$) &       $b$       &  A   & $e^b$ &  $R^2$  \\
all $k$  &  0.323 $\pm$ 0.014 & 0.43 & 1.38 & 0.96    \\
 odd $k$             & 0.308 $\pm$ 0.011 & 0.62 & 1.36 & 0.99 \\
  even $k$            & 0.344 $\pm$ 0.027 & 0.27 & 1.41 & 0.95 \\
\end{tabular}
\caption{Exponential fit for the orbit-counting function $N(k)$.}
\label{tab:orbitcountmodel}
\end{table}

\subsubsection{Extra symmetries and skewed data?} 
\label{sss: xtra symm}
\begin{figure}[H]
\includegraphics[width=12cm]{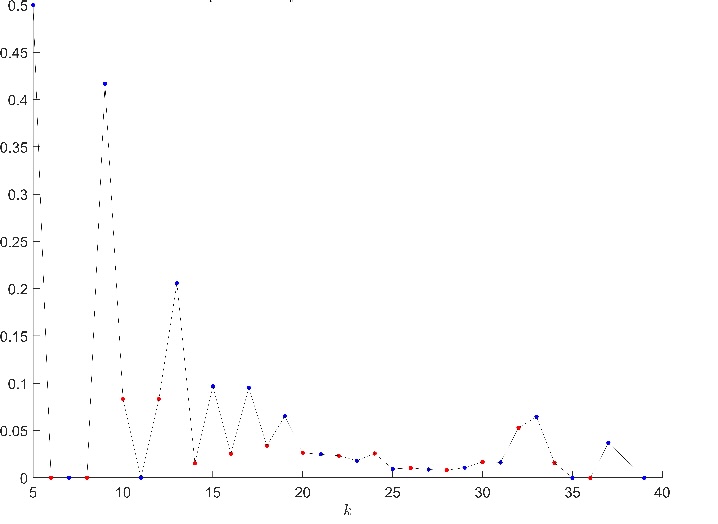}
\caption{Proportion of symmetric brake orbits as a function of $k$ in the equal mass case.}
\label{fig: SymmetryStats}
\end{figure}

Interesting anomalies  arise  when we split the data according to the parity of $k$.    The exponential fit looks measurably   different depending on  the  parity of $k$, as evidenced in 
table \ref{tab:orbitcountmodel}. 
The  difference is likely   due to  the presence of many  symmetric  brake orbits  for low values
of $k$ {\it but further data would have to be gathered to give this idea more solidity.}  
Figure \ref{fig: SymmetryStats} expresses   relative percentage of symmetric orbits  as a function of $k$
in the equal mass problem.

\begin{figure}[H]
 \includegraphics[width=8cm]{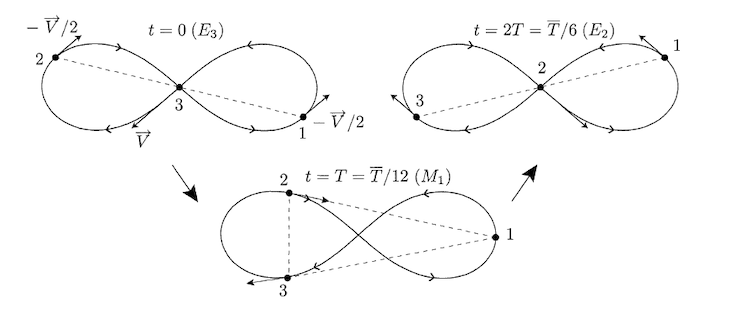}
  \caption{Velocity symmetries of types 2 and 3  illustrated in  the eight. The type 2 symmetry is depicted by the top two eights,
  and type 3 by the bottom eight. }
  \label{fig: eights} 
 \end{figure}

\begin{figure}[H]
  \centering
  \includegraphics[width=0.32\textwidth]{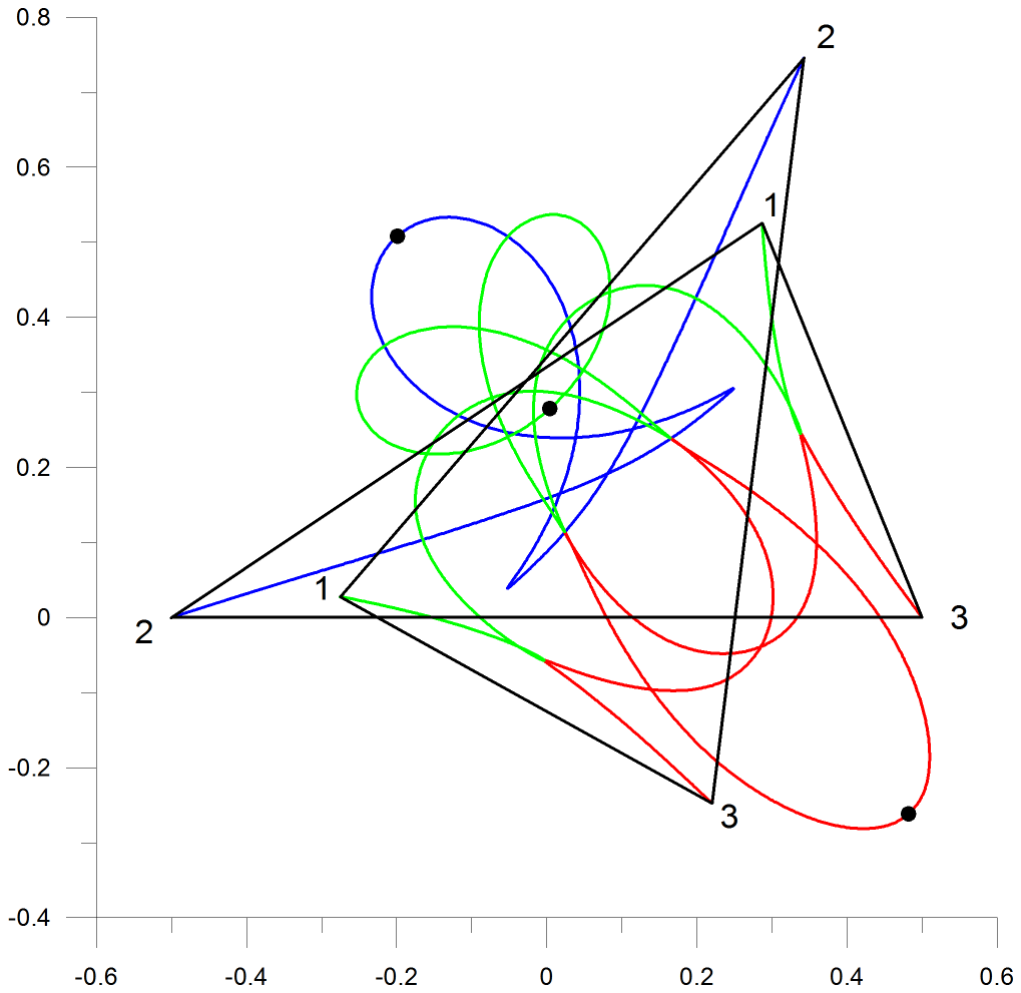}\hfill
  \includegraphics[width=0.32\textwidth]{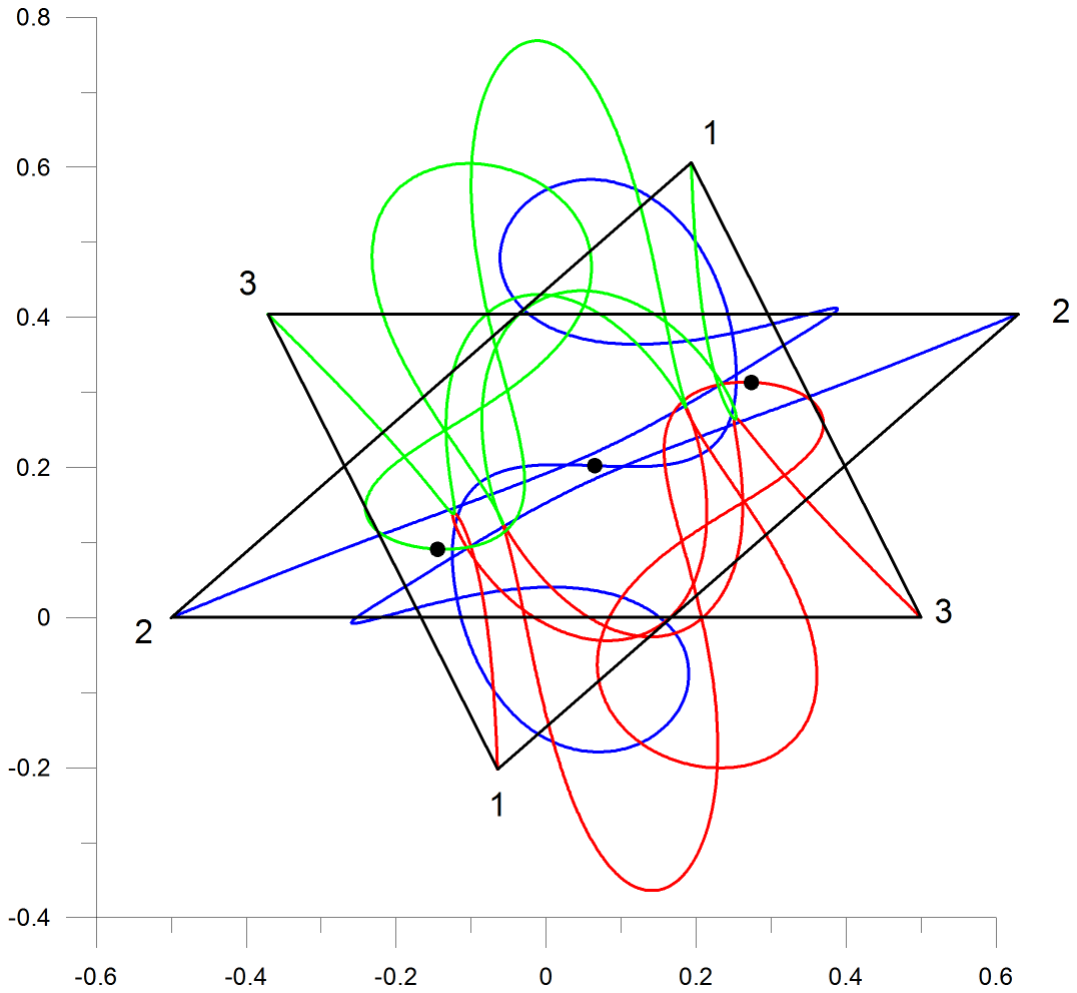}\hfill
  \includegraphics[width=0.32\textwidth]{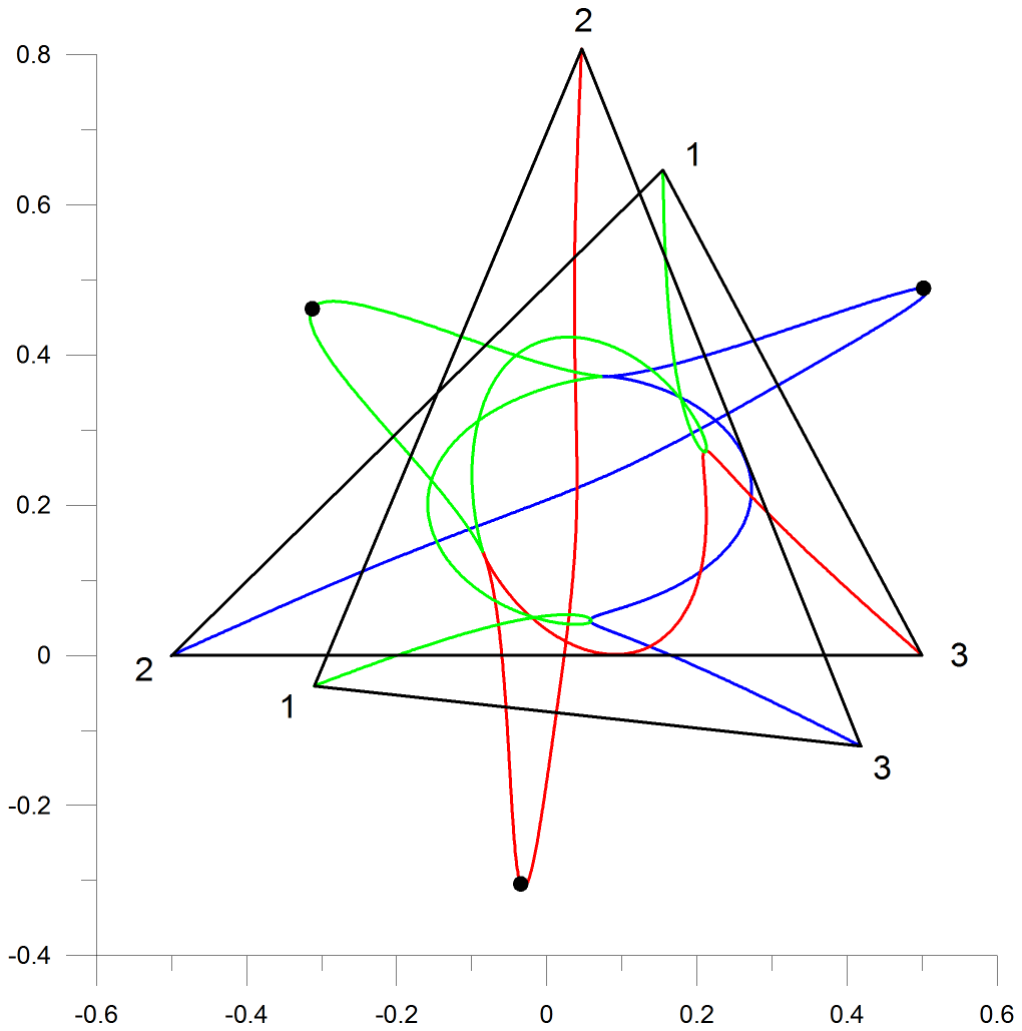}
  \caption{Examples of each type of symmetry}
  \label{fig: types}
\end{figure}

In a symmetric brake orbit  the two brake triangles, one at $t= 0$, the other at $t = T/2$,  are congruent, related
  by a symmetry $R$  gleaned from  what   happens at the quarter-period
$t = T/4$.  In some instances $R$   permutes masses.  
Here are the three  symmetry types we  are aware  of for   equal mass brake orbits.  
\begin{itemize} 
\item{Type 1)}[self-dual] (First figure of figure \ref{fig: types}.) $T/4$  the bodies are in syzygy.  Their velocities are  perpendicular to the line of syzygy.
$R$ is reflection about this line.   $k$ is odd.
 
\item{Type 2)} ((Second figure of figure \ref{fig: types}.) At $T/4$ the   bodies are in syzygy.  Their velocities are not  perpendicular to the
line of syzygy   but instead   satisy the   Eulerian half-twist   condition of the figure eight orbit velocities at its collinearites.
(Top two eights of figure \ref{fig: eights}.)
$R$ is rotation by 180 degrees combined with a permutation of two of the bodies.  $k$ is odd.  

\item{ Type 3)} (Third figure of figure \ref{fig: types}.) At $t = T/4$ the bodies are not in syzygy but    form an isosceles triangle.  Velocities at $T/4$ are   appropriately symmetric about this
triangle's axis according to the velocity conditions of the figure eight orbit at its isosceles  instants.   
(Bottom eight of figure \ref{fig: eights}.)  $R$ is reflection about the symmetry axis of the
isosceles  triangle combined with a permuation of two of the bodies.  $k$ is even. 
\end{itemize} 
Only type 1 [self-dual] symmetry exist for periodic brake orbits with  general mass ratios. 

\section{Isosceles and Collinear considerations}

The  bounding edges of the Anosova domain represent the isosceles   and collinear   subproblems of the freefall three-body problem. These 
subproblems are   easier to understand  than   the  full three-body problem.  We can, at times,   make use of  knowledge achieved in  one of these 
subproblems in order to obtain  a  deeper understanding of   the    full problem;  that is,   we can move inward from pictures made  along an   edge of the  Anosova diagram
  into a  picture valid into the  interior.    Here we present two such examples.  
  In one, through an understanding of the Isosceles problem   we gain a better  understanding of the fine structure of cylinder sets near to the Euler configuration.
  In the second example, we use knowledge of periodic orbits in the subproblems to  gain some feeling for the  periodic brake orbits in the full problem.
  
  \subsubsection{Isosceles $k$-intervals to stutter cylinder sets}
  Recall that in section \ref{subsec: collision syz} we extended our syzygy sequences so as to allow for orbits with collisions.
  In this way, every freefall orbit which is not collinear for all time has a syzygy sequence attached to it.  Isosceles freefall solutions
  always have collisions, with the single exception of the Euler freefall collinear solutions. 
   Consider the   isosceles problem with  $1$ at the vertex, so   the $y$-axis edge of the
  Anosova diagram.  For this subproblem,  
  $r_{12} = r_{13}$ throughout the motion,  so syzygies of type $2$ and $3$ do not occur.  The only types of syzygies occuring  are  $1$, which is necessarily an Euler configuration
  $E_1$,  
  a binary collision $B = B_{23}$ and a triple collision $T$.    Generic     points on $y= 0$  will have sequences in only the letters $1$ and $B$.  
  In this way we divide up the $y$-axis into open $k$- intervals, each interval corresponding to those isosceles brake initial conditions
  sharing the same length $k$ sequence in $1$ and $B$.  The endpoints of intervals are isosceles brake orbits ending in triple collision.
  
  In 1981 Sim\'o \cite{Simo_triple2}   proved in   Proposition 6.1  that for every  natural number $k$  there is an  isosceles  brake configuration $p_k$ on the $y$-axis whose sequence is $1^k T$ with $p_k \to E_1$ as $k \to \infty$.   Such a point splits the axis $y > 0$ near  $E$ as follows:
    \begin{figure}[H]
  \label{fig: cutting intervals}
\begin{tikzpicture}
  \draw[blue, thick] (0,0) -- (3,0);
  \draw[->, gray, thick] (3,0) -- (11,0);

  \fill (3,0) circle (2pt) node[above] {$1^k T$};
\fill (0,0) circle (2pt) node[below] {$E_1$};

  \node[blue, below] at (1.5,0) {$1^k 1 $};
  \node[gray, below] at (8,0) {$1^k B $};

  \node[below=0.5cm] at (6,0) {$y$-axis};
\end{tikzpicture}
 \end{figure} 
  Recall that the cylinder sets in the symbols $1, 2, 3$ are {\it open subsets} of the Anosova plane.
  This tells us that the set $1^k 1 = 1^{k+1}$ can be thickened into part of the open set $1^{k+1}$ near $E$.  
  If we perturb points on $1^k B$ off-axis, the $B = B_{23}$ will break up into either a $2$ or a $3$.  Upon perturbing off-axis,
  into the Anosova domain  we must get the following figure. The line is the isosceles ($y$) axis and the region   $x >0$ is below the  line. 
 \begin{figure}[H]
  \label{fig: cutting strip}
\begin{tikzpicture}

  \fill[blue!15] (0,-1.5) -- (0,1.5) -- (2.134,1.5) -- (3,0) -- (2.134,-1.5) -- cycle; 
  \fill[red!15]  (2.134,1.5) -- (11,1.5) -- (11,0) -- (3,0) -- cycle;                  
  \fill[gray!15] (2.134,-1.5) -- (11,-1.5) -- (11,0) -- (3,0) -- cycle;                

  \draw[dotted] (3,0) -- (2.05, 1.65);
  \draw[dotted] (3,0) -- (2.05,-1.65);

  \draw[->, thick] (0,0) -- (11,0);

  \fill (3,0) circle (2pt) node[above] {$1^k T$};

  \node at (1.5, 0.9) {$1^k 1$};
  \node at (7,   1.0) {$1^k 2$};
  \node at (7,  -1.0) {$1^k 3$};
  \node at (5.2,-0.3) {$1^k B$};

\end{tikzpicture}
\end{figure}

These considerations inspired us to search for the cylinder sets $1^k$.  They turn out to be very tiny.
  We briefly saw the
  set $11$ above under the magnifying glass in figure \ref{fig: syz discs}. 
Here are   pictures in the Anosova diagram for  $1^5, 1^6$ and $1^7$. 
  \begin{figure}[H]
 \includegraphics[width=4.8cm]{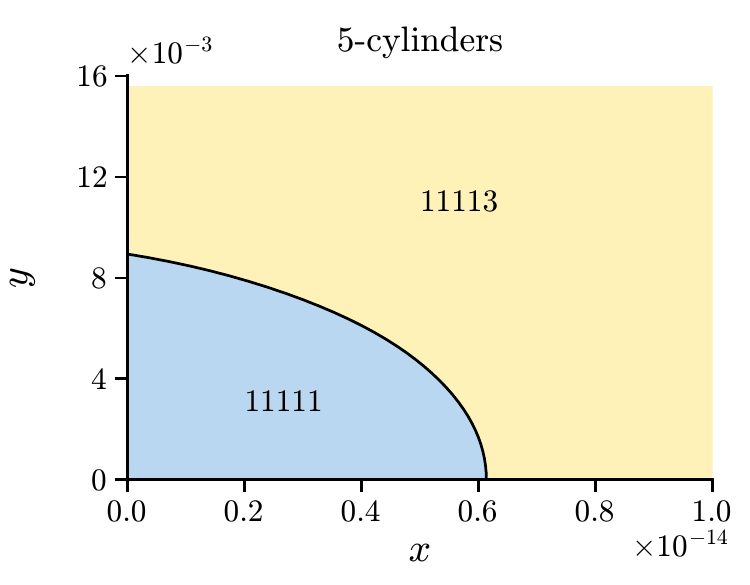}
  
  \includegraphics[width=4.8cm]{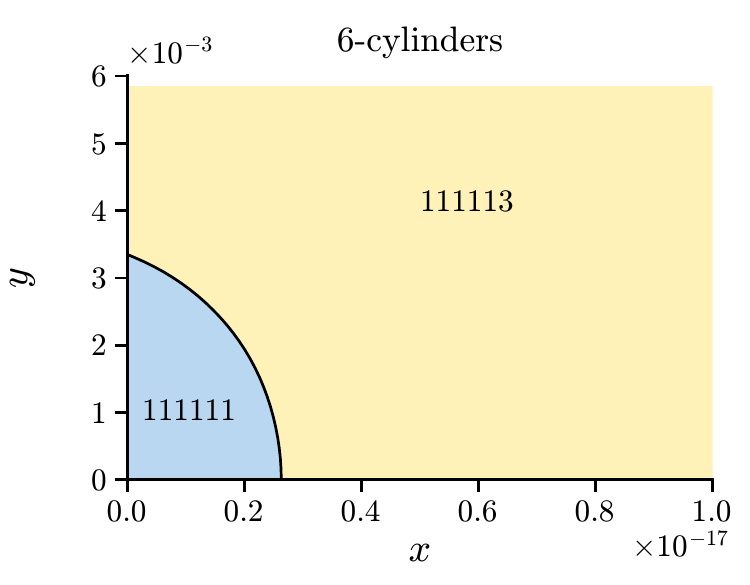}
  
  \includegraphics[width=4.8cm]{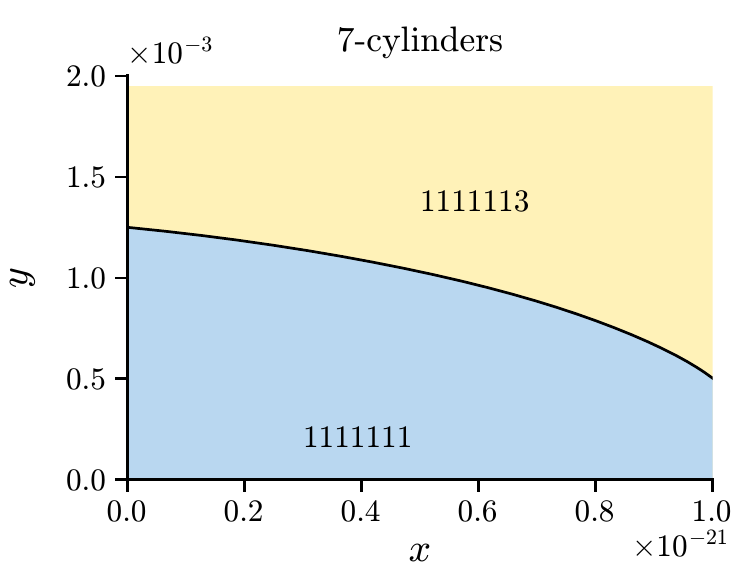}
 \caption{Cylinder sets $1^k$ and $1^{k-1} 3$ branch out from the  isosceles triple collision points $p_k = 1^{k-1} T$, $k = 5, 6, 7$ .}
  \label{fig: stuttersets}
\end{figure}
\noindent Note the scales on the axes are magnified  by drastically different amounts.

An inspection of the y-axes allows us to see the points $p_k = 1^{k-1} T$ as the point along the axis where the blue changes to
grey.  A reading of the   abscissa $y_k = y(p_k)$ in the three figures shows that $y_k$  decreases by approximately
$3$ when we go from $k$ to $k+1$; in other words: 
$$y(p_k) \approx 3 y(p_{k+1}).$$
and indicated here:
  \begin{figure}[H]
  \begin{tikzpicture}
  \draw[->] (0,0) -- (11,0);

  \fill(0,0) circle (2pt) node[above]{$E$};
  \fill (1,0) circle (2pt) node[above] {$1^6 T$};
  \fill (3,0) circle (2pt) node[above] {$1^5 T$};
  \fill (9,0) circle (2pt) node[above] {$1^4 T$};

  \node[below] at (6,0) {$y$-axis};
  
\end{tikzpicture}
\end{figure}

 We will now explain this factor of $3$ in terms of the isosceles ``spiralling''
phenomenon which was discovered by  Devaney in 1980 \cite{Devaney}.
(Devaney's paper, and this spiralling in particular, was essential to Sim\'o's 1981 analysis.)
Here is that spiralling picture of Devaney's: 
\begin{figure}[H]
 \includegraphics[width=7cm, angle=270]{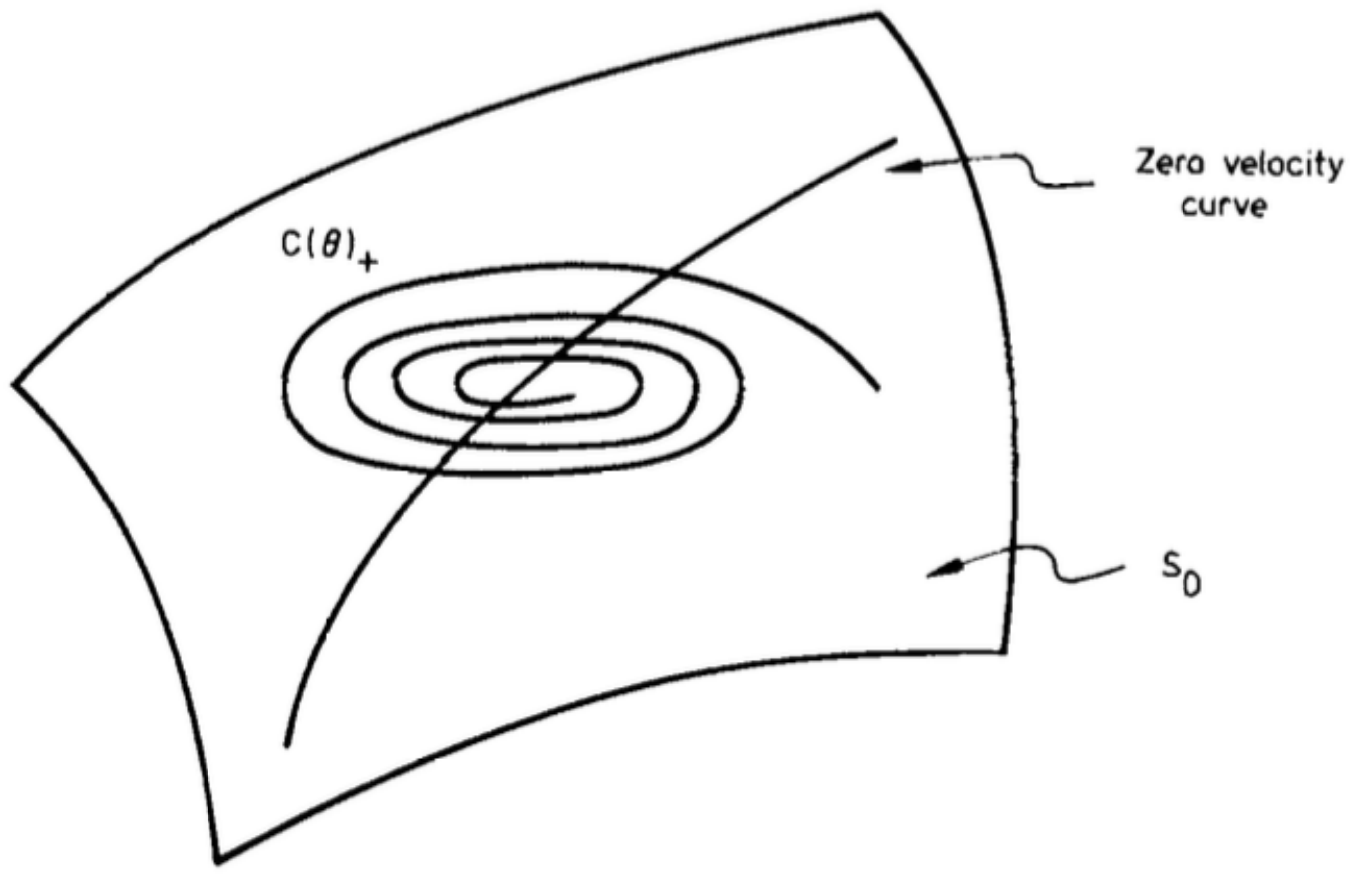}
\label{fig: spiral}
\end{figure}
The figure depicts a 2-dimensional slice $S_0$ of the 3-dimensional constant energy isosceles phase space.
The zero velocity curve indicated  is the Hill boundary -- so the locus of brake initial conditions for the given (negative) energy.  
It corresponds to our isosceles axes in the Anosova diagram. 
$S_0$ is chosen so as to contain this zero locus.   The spiral indicated   is the intersection of  $S_0$ with a  stable manifold associated
to total collision.   This stable manifold is associated to one of the   two `incoming' Lagrange equilibria.
The missing center 
around which the spiral is spiralling is the   Euler homothety orbit at its brake point.   

We describe the spiral in more detail as a   stable manifold.  Devaney used McGehee's blow-up method to add a collision manifold
to the flow.   The extended flow has three pairs of critical points, one pair for each of the two Lagrange equilibria - an equilateral triangle and its reflection,  and one pair for the Euler homothety solution.
In each pair there is an `incoming' and `outgoing' member.   Any isosceles solution which ends in total collision and which is not the Euler solution
must lie on the stable manifold of one of these two incoming Lagrange equilibria.  This explains the indicated spiral.
  
The Euler orbit representing the spiral's center  hits the collision manifold at an incoming Euler  rest point in the extended flow.
 The eigenvalues of this Euler  rest point control the asymptotic shape of the indicated spiral.   At equal masses we are in the ``spiralling case''
 which means that  the eigenvalues are complex, of the form $\lambda_{\pm} = k_1 \pm i k_2$
with $k_1, k_2$ real which implies the existence of the spiral and also governs
the spiral's asymptotic shape.  The asymptotic shape is that of the parameterized spiral   $c(t) =  A e^{\lambda_+ t}$,
upon using coordinated to  identify the coordinate plane of $S_0$ with the complex line $\C$. 
(There is a reflected spiral for the other incoming Lagrange,  with spiral   asymptotic 
to $A e^{\lambda_- t}$.)  Expanding out   $c(t)  = A e^{k_1 t} e^{i k_2 t}$ we see that full turn of the spiral is   achieved by
the time translation  $t \mapsto t + 2 \pi / k_2$. In the process of one   full turn
then the  radius of the spiral increases according to $r = A e^{k_1 t_0} \to r_1 = A e^{k_1 (t_0 + (2 \pi /k_1))} = \beta r_0$
where the factor $\beta$ is $$\beta = e^{2 \pi k_1 /k_2}.$$  The zero velocity curve represents a ray slicing across the spiral
so   successive  intersections are governed by this growth law.  Our $p_k$ are these intersections and the
coordinate $y_k$ represents radius.   Thus our prediction coming from Devaney's spiral  is
$$y_k = \beta y_{k+1} \text{ with }  \beta = e^{2 \pi k_1 /k_2}$$

To see that $\beta \approx 3$ in our equal mass case 
we go to the   equations lying between eq (2.2), pp 259 of Devaney,
and the end of the proof of Proposition 4,   a paragraph or so past the statement of Proposition, in order to extract the values of $k_1$ and $k_2$. 
The Euler point corresponds to $\theta = 0$ so $\cos(\theta) = 1$ in Devaney's formula for eigenvalues.
He writes the eigenvalues as $\zeta^{\pm}$.  The quantity $sgn(v) = -1$ since $v  = -1$ for `incoming'.
When $m_1 = m_2 =m_3 = 1$ the quantities $V(0)= -5/ \sqrt{2}$ while $V''(0) = 7/\sqrt{2}$.  Plugging in
to the formula we get that $k_1 = \frac{1}{2} \frac{1}{\sqrt{2}}$ and $k_2 = \sqrt{5.1}$.  Then $2\pi k_1 /k_2 = \pi/\sqrt{10.2} \approx .984$.
Thus, just working to one significant digit,  $\beta \approx e^1 \approx 3$ as claimed.

\subsection{Periodic orbits} 
\label{ss: POs}
There exist  infinitely many periodic isosceles brake orbits.
Sim\'o proved this   in the same   1981 article  \cite{Simo_triple2} discussed above.
Indeed Sim\'o    proved  the existence of a   periodic  brake orbit in {\it every} open $k$-interval of the isosceles zero-velocity curve at
constant energy.    
See his Proposition 6.2.  Moreover, his orbits were self-dual.  \rmont{define self-dual or delete term}
They thus executed the symbol sequence (in $1$'s and $B$'s) of their containing $k$-interval during their quarter-period.     
 Nia-Chia Chen  \cite{Chen, Chen2}   in 2014  used a different method,  one still founded  on McGehee regularization, to   establish  the existence of   more    explicit infinite  families of periodic brake orbits
 in  the isosceles three-body problem.  She  gave concrete pictures for many of them.   
 
 We cannot analytically continue or homotope periodic families while fixing energy and angular momentum and masses.  We expect them
 to be finite in number if we fix a bound on their period -so we have no 1-dimensional
 family to follow in all likelihood.  Nevertheless,   the existence of infinitely many isosceles brake orbits, along with the numerics
 on periodic orbits described earlier, 
 strongly suggests the existence of infinitely many periodic brake orbits arising from points in the interior of the Anosova domain.

We do not know whether or not there are infinitely many periodic collinear brake orbits.  
 The  paper \cite{Tanikawa3} provides strong evidence that there are.   However,
 by varying masses we have found a number of  {\it linearly stable} periodic collinear brake orbits.
 KAM considerations  then suggest an infinite number of satellite periodic orbits near to such orbits.
 Work in this direction is presented in the next section.   The numerics described
 in that next section  were obtained by following along the lines of investigation for satellites of the eight
 initiated by Sim\'o in   \cite{Simo1}

\section{Stable brake orbits and their quasiperiodic satellites.}
\label{sec: stable}  
Although there appear to be no linearly stable periodic orbits for equal masses, 
IH found some for mass ratios $2:3:4$.  Later seven small families for different mass ratios  were described in   \cite{Maiss}.
All   these  linearly stable periodic orbits  presumably give birth to KAM tori which in turn support quasi-periodic orbits.
  We expect some  of these torii to   intersect the Hill boundary and so expect 
the existence quasi-periodic brake orbits.  (We thank Rick Moeckel for email discussions around this property.) We will report on   IH's orbit here and refer again to \cite{Maiss} for those other seven.   

\begin{figure}[H]
   \centerline{\includegraphics{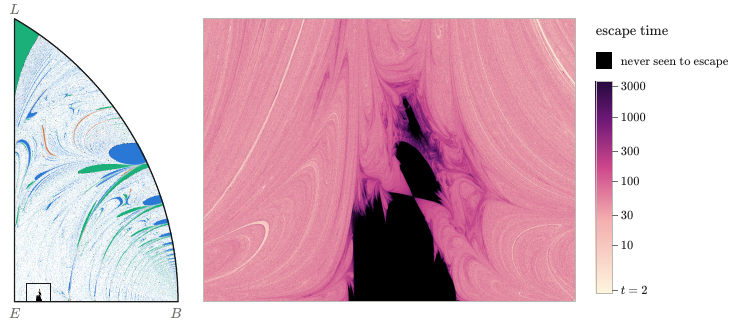}}
 \caption{Left: the Anosova sector at masses $2, 3, 4$ (mass 3 at $(-\tfrac12, 0)$, mass 4 at $(\tfrac12, 0)$, mass 2 at $(x, y)$), each start colored by the body that escapes as in Figure \ref{fig: mass escape}; the small black region near $E$ is never seen to escape. Right: the outlined region, each start colored by when a body escaped. Black: never seen to escape, either still bound at $t \approx 3600$, judged stable (bound at $t \approx 1800$), or inside the island (not computed, as its neighbours were stable). Escape times past $t \approx 180$ are right for a region but not for each start. Times are in crossing times.}
 \label{fig: island times}
\end{figure}

 These orbits were found by looking   for orbital stability rather than periodicity. IH computed decay-time maps: coloring each
 brake initial condition with colors indicating   time to break-up, i.e. when   one of the  three masses is observed  to be flying
 off to infinity relative to the  other two -- necessarily an elliptically bound pair, never to return.    The algorithm then  looks  for spots where no   decay at all occurs  within the time computed (white in IH's maps, black in ours). Such a spot, very small, appeared for one ordering of the masses $2, 3, 4$; Figure \ref{fig: island times} shows it as we computed it. Inside this spot lie some  linearly stable periodic brake orbits without collisions. The spot appears to grow out of a simple collinear periodic brake orbit $P$ on the boundary of the Anosova domain.

\subsection{The periodic orbits} 
\begin{figure}[ht]
  \centerline{\includegraphics{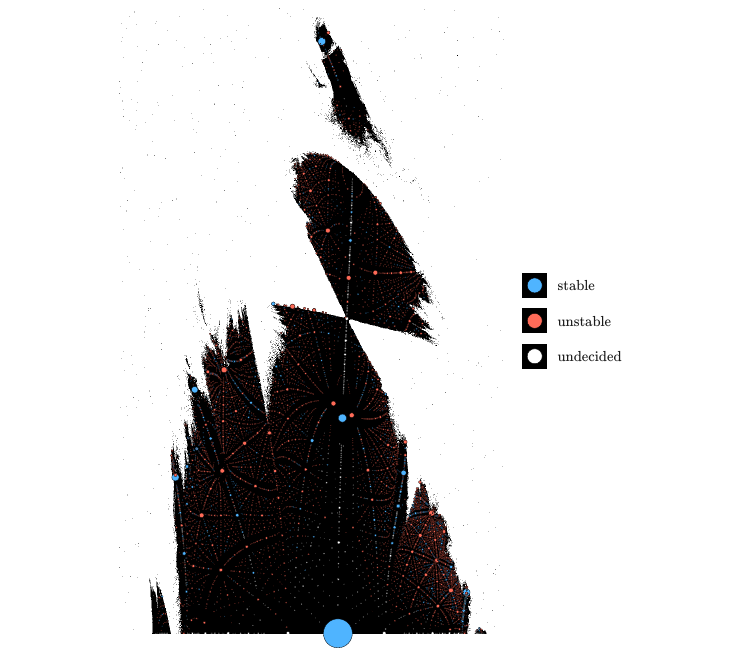}}
  \caption{Stabiliy island with periodic orbits marked within.  Note the apparent curvilinear lattices formed, seemingly  centered
  on `stronger'  stable orbits. We believe these approximate lattices  arise,    to a good degree of
  approximation  by taking the inverse image(s)   of the integer   lattice in two-frequency space,
  under something like a frequency map.  This `frequency map' we imagine to be a composition of three maps:
  (1) a  Birkhoff-normal form sending points in the slice to approximate action-angle coordinates valid near  the strong orbits,  (2) the projection onto the two actions, and (3)  the frequency map associated to the (approximate)   energy written in the action coordinates alone.   }
  \label{fig: island orbits}
\end{figure}

Inside the island, ST searched for periodic brake orbits that come back to rest within 200 periods of $P$. The search found 6346 orbits with both rest positions in the island. Each comes back to rest after very nearly a whole number $k$ of periods of $P$. Their number grows quickly with $k$: 131 orbits have $k \le 50$ and 908 have $k \le 100$. The list is not complete, since a second, finer pass of the search added 6\% more. Of the 6346 orbits, 984 are linearly stable and 4792 are unstable. For the other 570, a pair of eigenvalues equals 1 to within the precision of the computation, so even double-double precision cannot decide. Figure \ref{fig: island orbits} shows where they come to rest. We now describe the two linearly stable orbits with the shortest periods: the collinear orbit $P$, and IH's orbit $H$. 

\begin{figure}[H]
   \centerline{\includegraphics{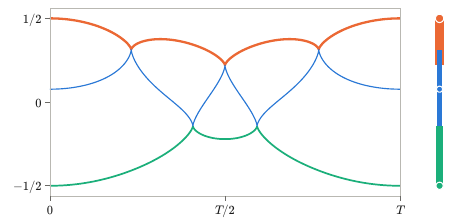}}
 \caption{The collinear orbit $P$ over one period: the position of each body on the line against time. The curves meet at the five collisions of mass 2 (blue), alternately with mass 4 (orange) and mass 3 (green). All three are at rest at $0$ and $T$, and mass 3 is also at rest at $T/2$. Right: the paths on the line, with each body's starting position marked.}
 \label{fig: P}
\end{figure}

 The orbit $P$ is collinear. Mass 2 starts at rest at $x = 0.0770035629340$, between mass 3 and mass 4. It collides five times per period, alternatively colliding  with mass 4 and mass 3. At the half period it hits mass 4 while mass 3 is momentarily at rest. After one period, $1.77894476749$ crossing times (Appendix), all three bodies are at rest again in the starting position (Figure~\ref{fig: P}). $P$ is linearly stable. IH found strong evidence for $P$, and ST confirmed it with the Levi-Civita regularized equations.
 
 The orbit $H$ starts with mass 2 at rest at $x = 0.0773074666120350770548$, $y = 0.0142902206712152829553$ and returns to 
 rest   after $7.0000002$ periods of $P$  at the mirror image $(x, -y)$ of its start. It is linearly stable. 
 It starts out nearly collinear and remains so,   mass 2 lying approximately  between the other two
 and shuttling rapidly back and forth between them.  
 The rough line of motion approximately containing the three at any given instant oscillates at a time scale slower than  the shuttling back and forth of
  mass 2.  In this shuttling mass 2 repeatedly suffers near-collisions with masses 3 and 4, mostly alternating, these  
 closest approaches  being  on the order of  $10^{-7}$ to $10^{-4}$. 
 The orbit is self-dual, i.e. of Type 1 as described above in subsubsection \ref{sss: xtra symm}.

\begin{figure}[H]
   \centerline{\includegraphics[width=0.8\textwidth]{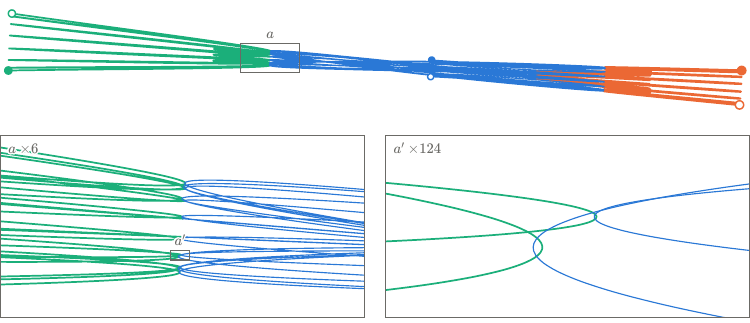}}
 \caption{The linearly stable periodic brake orbit for masses $2, 3, 4$, over half a period. It stays nearly collinear: the lightest body (blue) shuttles back and forth between the other two, nearly colliding with each in turn. (a) and (a$'$): two successive magnifications of its near-collisions with the green body.}  
 \label{fig: linBrakeGofen}
\end{figure}

 Figure \ref{fig: linBrakeGofen}, redrawn from an original supplied by Alex Gofen, illustrates this orbit. 

 \subsection{Quasiperiodic neighbors} 

Every start in Figure~\ref{fig: island times} is at rest, so it lies on the Hill boundary. If the orbit from such a start lies on a KAM torus then  it is a quasiperiodic brake orbit. We look for these orbits  by studying the return map that  the flow induces on a   Poincar\'e section.  The section is obtained  
numerically by recording the local maxima of the moment of inertia $I$.  Analytically we can think of it as defined by  setting  $\dot I = 0$ where $\dot I = \langle q, v \rangle$ and throwing out crossings where $\ddot I < 0$.
  Every brake start lies on this section. Simó studied the neighbourhood of the figure eight in the same way, plotting the section points of chosen starts on the section of collinear configurations \cite{Simo1}. The experiments recorded here were computed by ST.
    
\begin{figure}[ht]
  \centerline{\includegraphics{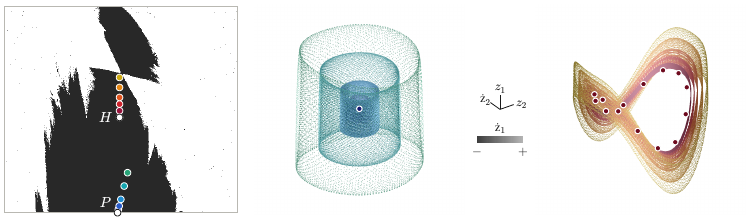}}
  \caption{Left: the island (black) with $P$, $H$, five starts above $P$ and five above $H$. Middle: the Poincar\'e sections at the maxima of $I$ of the starts above $P$, in the coordinates $(z_2, \dot z_2, z_1)$, each in its start's color, darker where $\dot z_1$ is smaller. Right: the same for the starts above $H$. Each axis is scaled separately. Dots: where $P$ (blue) and $H$ (red) meet the section.}
  \label{fig: tori island}
\end{figure}

\begin{figure}[ht]
  \centerline{\includegraphics{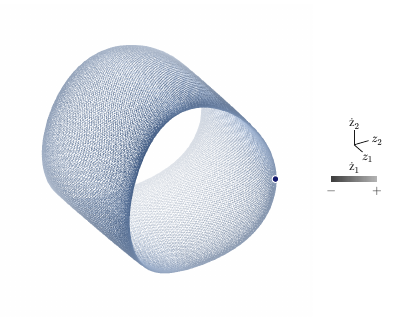}}
  \caption{The section points of the orbit from the start $(x, y) = (0.078, 0.009)$: its first 100\,000 maxima of $I$, in the coordinates $(z_1, z_2, \dot z_2)$, darker where $\dot z_1$ is smaller. Each axis is scaled separately. The dark dot is the start, where the orbit is at rest.}
  \label{fig: torus example}
\end{figure}

 The section is four-dimensional. For  coordinates on the section we record the position $z =(z_1, z_2)$ and velocity $\dot z = (\dot z_1, \dot z_2)$ of body 2
at   crossing in the Euclidean coordinate system 
whose x-axis connects mass 1 and 3.   Note $z$ is a local coordinate on shape space.  Figure \ref{fig: tori island} shows the section for starts near $P$ and near $H$ (see the live version \href{https://stevejtrettel.github.io/three-body-brake-orbits/quasiperiodic/}{here} \cite{repo}). The starts above $P$ lie on tori nested around the single point where $P$ meets the section, and the tori grow as the start moves away from $P$. The starts above $H$ lie on tori that wrap around the 14 points where $H$ meets the section. 
 Figure \ref{fig: torus example} shows one such torus, from the start $(x, y) = (0.078, 0.009)$. The orbit starts at rest at the marked point. It then winds around the torus with two frequencies, one in the plane $(z_1, \dot z_1)$ and one in the plane $(z_2, \dot z_2)$. The frequencies stay fixed over 100\,000 maxima of $I$, and they satisfy no resonance of order up to 40. It does not stray far from its progenitor $P$: its shape stays within $0.0098$ of the point where $P$ meets the section, and it starts $0.0091$ away. In this run the orbit never brakes again. Instead it keeps coming back near its start, nearly braked. Its shape returns to within about $10^{-7}$ of the starting shape or its mirror image, and its smallest speed falls to $1.4\times10^{-5}$, about $3\times10^{-3}$ of its typical speed. This is exactly what we would expect from a true quasiperiodic brake orbit: it brakes once, and then comes closer and closer to braking again without ever doing so.

\subsection{Other mass ratios}
\begin{figure}[ht]
  \centerline{\includegraphics{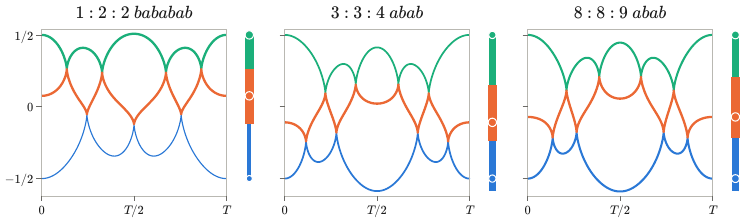}}
  \vspace{4pt}
  \centerline{\includegraphics[width=\textwidth]{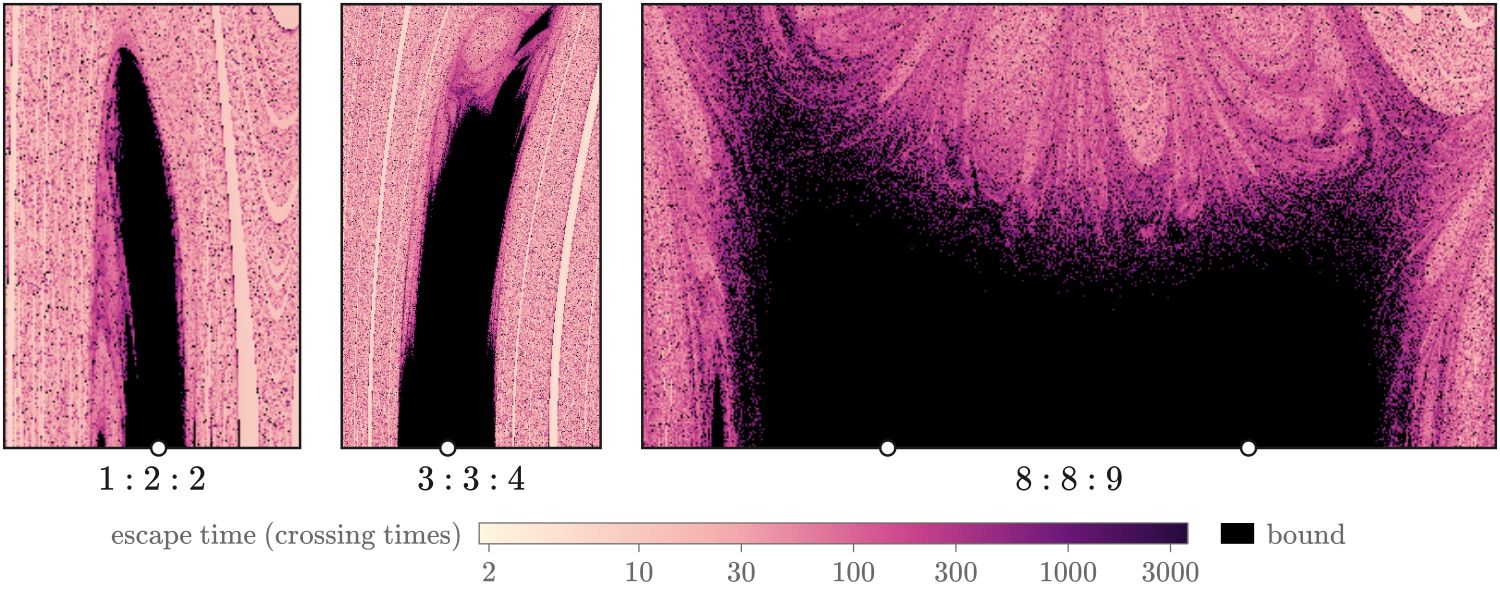}}
  \caption{\green{Top: the stable collinear brake orbits at masses $1:2:2$ (word $bababab$ in its full period), $3:3:4$ and $8:8:9$ (words  $abab$ in first half-period, so $ababbaba$ in a full period),   drawn in space-time over one period  as in Figure~\ref{fig: P}. The middle body (orange) starts at rest between the body at $-\tfrac12$ (blue) and the body at $\tfrac12$ (green). Bottom: escape times of brake starts near each orbit, in crossing times. Starts never seen to escape are black. The white dot marks the start of the collinear progenitor. At $8:8:9$ it comes to rest at a second position halfway through its period, and both are marked.}}
  \label{fig: other masses}
\end{figure}

 The island at $2:3:4$ is not the only one. The escape disc for masses $1:2:2$ (Figure \ref{fig: mass escape}) also has black regions: two small patches at the rim, mirror images of each other under exchange of the two heavy bodies. As at $2:3:4$, we can find the progenitor of each patch, a collinear periodic brake orbit (Figure \ref{fig: other masses}). The heavy body in the middle starts at rest at $x = 0.07587837418703$, between the light body at $-\tfrac12$ and the other heavy body at $\tfrac12$. After one period, $3.39731071608$ crossing times, all three bodies are at rest again in the starting position. Along the way the middle body collides seven times, alternately with the other heavy body and with the light body. Like $P$, this orbit is linearly stable. 

So at both $2:3:4$ and $1:2:2$ the island has a linearly stable collinear progenitor. Collinear brake orbits are much easier to find than others, since a collinear start has a single unknown, the position of the middle body. This suggests a way to look for islands at other masses: first search for linearly stable collinear brake orbits, then look for tori around them. In other words, we follow the strategy described
in subsection \ref{ss: POs} of  `leveraging' a strong understanding of the collinear problem into understandings in the interior of the Anosova plane. 
 Searching every mass ratio with integer masses from $1$ to $10$ for collinear brake orbits with up to ten collisions between rests yields $46{,}616$ examples, $50$ of which are linearly stable.

Two of the linearly stable orbits we found occur for mass ratios   $3:3:4$ and $8:8:9$, and have  the heaviest body sitting between two equal ones (Figure \ref{fig: other masses}) at the brake start. To compare these orbits we record the collisions of the middle body from one rest to the next as a word: $a$ for a collision with the body at $-\tfrac12$, and $b$ for one with the body at $\tfrac12$. The orbits at $3:3:4$ and $8:8:9$   both execute the word $abab$ in the first half-period, coming rest
at the half-period and then reversing the pattern to make the full  word $ababbaba$ in the full period.   At $3:3:4$ the middle body starts at $x = -0.1086708777$ and rests halfway at the mirror position $x = 0.1086708777$, and the period is $3.8010156150$ crossing times. At $8:8:9$ it starts at $x = -0.0709516342$ and rests halfway at $x = 0.1237868596$, and the period is $3.6974772684$ crossing times. 

 The orbits for  $P$ and the $1:2:2$ orbit both suffer binary collision at the half-period.  A binary collision
 at which the third body is instantaneously at rest works just like a  second brake instant as far as the dynamics around it:   if this collision 
 occurs at $t =T/2$ then the orbit satisfies   $q(T/2 + t) = q(T/2 -t)$,  travelling backwards along the
 path it executed during its first half-period to  arrive back at its original brake configuration.
 $P$ (Figure \ref{fig: P} )executes the word   $babab$ in a full period while   the $1:2:2$ orbit (Figure \ref{fig: other masses} , left top) executes the word  $bababab$ in a full period.

\noindent{\bf AI statement.} ST used Claude Opus 5.5 (Anthropic) in writing the code, in particular to manage long runs, to sort through the resulting data, and to assemble the graphics. Claude also helped ST become fluent enough in Julia for this work, and helped with the literature: it pointed out the existing packages the code builds on, such as those for Taylor integration and automatic differentiation, and suggested the use of Laskar's frequency analysis.

\noindent{\bf Acknowledgement.}
IH and RH acknowledge access to the Nestum cluster, HPC Laboratory, Research and Development and Innovation Consortium, Sofia Tech Park, funded by the National Roadmap for Research Infrastructures: 2018-2027.
ST thanks Andrew Solz for supporting our calculations and making these experiments feasible. Andrew wrote custom software to distribute the computations across a collection of computers, and contributed many thousands of CPU hours on his machines.  RM and ST remet and began collaborating
through a week-long conference ``Accelerating Mathematical Discovery: a crash course in AI and computation''  supported by the AI
For Math Fund  run by Renaissance Philanthropy and funded by XTX Markets so RM and ST  would like to thank that fund.   
The conference occurred Oct 28-December 1 and  was organized by
Thomas Brazelton, Nic Brody, and Eoin Mackall.   Brody and Eoin Mackall  are postdocs at UCSC and we would also  like to thank  them for going above and beyond by running that   conference.

\appendix

\section{Numerical methods}\label{app:numerics}  

\subsection{Equations and integrators}
We now say a bit about the computations behind the figures and experiments of this paper. ST integrated Newton's equations for three bodies in the plane, with $G = 1$ and the centre of mass at rest at the origin. Each start places the bodies at rest in a chosen shape, scaled to a fixed energy. All times in the paper are in crossing times (Appendix \ref{app:crossing}).

 The equations of motion are singular at binary collisions, and brake orbits pass close to them. Near such a passage, integration in Cartesian coordinates is slow and inaccurate. We therefore regularize: after a change of coordinates and of time, binary collision becomes a regular point of the equations. We use two regularizations, each as a check on the other. The first is switching Levi-Civita regularization. A pair of bodies is put in its Levi-Civita coordinates when its distance falls below $0.1$ times the distance between either body and the remaining far   body. We return to standard Newtonian inertial coordinates
when the distance between the close pair rised to above  $0.2$ times their distance from the third far body.  The second is the simultaneous regularization of Moeckel and Montgomery \cite{MM}, which removes all three binary collisions at once in one set of coordinates. Triple collision stays singular in both implementations.
(We do not implement McGehee regularization near triple collision).

 ST's programs are written in Julia \cite{julia}, and are available with the paper \cite{repo}. For surveys over many starts we integrate in double precision with Verner's ninth-order Runge--Kutta method \cite{verner}, as implemented in DifferentialEquations.jl \cite{diffeq}. For single orbits we need higher accuracy, and use the Taylor series method of TaylorIntegration.jl \cite{taylorint}. These runs are in double-double arithmetic, about 32 digits, at tolerance $10^{-28}$. We use them to confirm results from the surveys, to find periodic orbits by Newton's method, and to compute their stability. We obtain the linearized flow by forward-mode automatic differentiation (ForwardDiff.jl \cite{forwarddiff}). In regularized coordinates the independent variable is a fictitious time, and physical time $t$ is integrated as a dependent variable. Automatic differentiation therefore gives derivatives at fixed fictitious time. At each return to Cartesian coordinates we convert them to derivatives at fixed $t$, so we can carry the linearization onwards.

\subsection{Syzygies and cylinder sets}
Figures \ref{fig: cyl sets}, \ref{fig: syz discs} and \ref{fig: mass cyl} colour each start by the first $k$ letters of its syzygy sequence. The syzygies are the zeros of the signed area of the triangle. After each step of the integration we check whether the area has a zero inside the step. It does if the area changes sign between the two ends of the step. The area can also cross zero and cross back within one step, and its rates of change at the two ends show when this can happen. We then find the time of each zero, computing the states inside the step by integrating again from its start. The letter is the body in the middle at that time.

Finding every syzygy is delicate, because syzygies can come very close together. Near a binary collision the triangle flattens and turns rapidly. In one of our starts, two syzygies occur at a near-collision where the two bodies are only $10^{-14}$ of the triangle's size apart. A cylinder set is defined by its word, so missing such a pair, or inventing one, puts the start in the wrong set.

To decide which letters to believe, we integrate each start twice and compare. A letter is kept only as long as both integrations produce it. The two integrations can use the same integrator at two tolerances, or two integrators at the same tolerance. We did both. Regularization proved to be essential: at $10^{-13}$ the two regularized integrators agree to 94 syzygies on average, whereas the unregularized integrations diverged in the 30s.

\subsection{Escape}
 In Figures \ref{Julia}, \ref{fig: mass escape}, \ref{fig: escape zoom} and \ref{fig: island times} we plot the long-term behaviour of three-body systems from millions of starts, coloured by which body escapes while the other two form a bound pair. Along a brake orbit two bodies often pair up, separate, and pair up again many times, so escape must be defined with thresholds. We say that a body has \emph{escaped} when four conditions hold: (1) the other two bodies are apparently bound to each other, (2) the escaping body is moving away from the apparently bound pair, (3) the distance from the escaper to the pair is at least ten times the largest distance between the distance between the bodies forming the pair,   and (4) the  energy of the escaper  relative to the  pair is   positive by a fixed margin. Varying these thresholds over a wide range never changed an escape verdict, and when the runs were continued, no body judged the have escaped ever returned.

 Chaos makes the escaping body change rapidly from start to start, often at scales below a pixel. Figure \ref{Julia} shows this for equal masses. Each panel splits every pixel of the one before into four. Many of these orbits needed higher precision: double-double, and up to 64 digits where double-double could not decide. Even so, at each finer level the escaping body still varies within a single pixel of the level before.

 In the remaining escape pictures we use the following colouring scheme. Together with the orbit, the integration computes the derivative of the final positions with respect to the start. This derivative times the width of a pixel predicts how far apart   orbits from different starts within the same pixel typically end up. We measure this predicted spread as a fraction of the size of the triangle. If the predicted spread is below $0.1$, the pixel is drawn in the full colour of its escaping body. Above $0.1$  
  the colour fades toward white, reaching a third of full strength at a spread of $2$. (Mixing all three colours with equal strengths
  of a third yields white.)  Pixels whose orbit has a derivative larger than $10^{10}$ are all marked white as well.

\subsection{Periodic brake orbits}
 A brake orbit is periodic if it comes to rest again. When all three bodies are at rest, the moment of inertia $I$ has a local maximum as a function of time along the orbit. So we follow the orbit from its start to its $k$-th local  maximum for $I$, and ask that the rate $\dot z$ of its shape vanish there. For a start $(x, y)$ in the Anosova plane these are two equations in two unknowns, or one equation in $x$ when the start is collinear. We solve them by Newton's method, in double-double at tolerance $10^{-28}$, with derivatives by central differences. If the orbit next  comes to rest at its own starting configuration, then the  time to that  local maximum is its period. 
This   only happens if, at the   half-period, there is a   binary collision with the third body at rest, as indicated in figure \ref{fig: P} for the orbit $P$. 
(See also the brief description   in the paragraph immediately preceding figure \ref{fig: other masses}.) 
Otherwise the orbit  comes to rest at a different  point in configuration space, and its period is twice the  time it takes to get to that other point.

 To find the orbits in a region of starts, such as the island of Figure \ref{fig: island times}, we cover the region with a grid. Each grid start is integrated once, through its first $K$ maxima of $I$, and $\dot z$ is recorded at each. A grid cell can hold a zero of $\dot z$ at the $k$-th maximum only if $\dot z$ at its corners is small compared with how much it changes across the cell. Such cells are cut into four, twice, and the others are dropped. Newton's method starts from each of the smallest cells where $\dot z$ appears to vanish.

 For collinear starts, things are even more straightforward (since binary collisions prove no obstacle with the regularizations). We scan the line of positions $x$ of the middle body. Each start is integrated once, through a fixed number of collisions. A change of sign of $\dot z_1$ between neighbouring starts, at the same maximum of $I$, marks a rest. Where neighbours differ in their sequence of collisions, the scan is refined until these neighbouring orbits  are $10^{-6}$ apart. 

 To investigate stability, we linearize the equations along the orbit and follow the linearized flow for one period. With the centre of mass at rest at the origin the state has eight coordinates, so this gives an $8 \times 8$ matrix $M$. Four of its eigenvalues equal $1$ for every periodic orbit. 
The other four come in two pairs $\lambda, 1/\lambda$, with $\lambda \ne 0$.  If any one of these   is neither on the real axes   nor   the unit circle, then the same holds  for all four and the quadruple that they make must have  the  form  $\{ \lambda,   1/\lambda , \bar \lambda, 1/\bar \lambda \}$.
The orbit is linearly stable if and only if all four    eigenvalues  lie 
on the unit circle and none are $\pm 1$.    But eigenvalues are expensive to compute and we lose accuracy computing them.  Traces of a  matrix and its powers  are easy and accurate to compute.  We take advantage of this fact by forming the   sum   $S = \lambda + 1/\lambda$ for  each pair to  arrive 
at  two   numbers $S_1, S_2$. (They are real except in the `come in a quadruple' case.)
  One verifies that all 4 eigenvalues lie on the unit circle, away from $\pm 1$,  if and only if
both $S_1$ and $S_2$ satisfy $|S_i| < 2$, in which case both $S_i$ are real.
But  $tr(M) - 4 = S_1 + S_2$ and   $Tr(M^2) = S_1 ^2 + S_2 ^2$ so we can extract from these traces 
the pair $\{S_1, S_2 \}$  without needing to diagonalize $M$.  
We do so, computing $\{S_1, S_2 \}$ at tolerances $10^{-24}$ and $10^{-28}$.  We do so having computed $M$ in two different ways
and then form the difference   to arrive at an   error estimate $\epsilon$.    
We call an orbit stable if each $S_i$ is  a distance at least $1000 \epsilon$    from $\pm 2$ and
both  satisfy  $|S_i| < 2$.   If    either pair satisfies $|S_i -  \pm 2 | < 1000 \epsilon$
or $|S_i | > 2 + 1000 \epsilon$ then we declare the orbit to be unstable.   
Otherwise we leave it undecided.  

\subsection{Tori}
In Section \ref{sec: stable} we found orbits near $P$ and $H$ that appear to lie on KAM tori, and so to be quasiperiodic. We study them on the Poincar\'e section at the maxima of $I$, which we find in the same way as syzygies. An orbit on a torus meets the section in points that turn around the torus at two fixed frequencies, which we can read off in the planes $(z_1, \dot z_1)$ and $(z_2, \dot z_2)$, while a chaotic orbit has no fixed frequencies. We therefore measure the two frequencies and check that they stay the same along the orbit, an idea we take from Laskar's frequency analysis \cite{Laskar}.

 To measure a frequency, we write the section points in the plane $(z_i, \dot z_i)$, centred at their mean, as a sequence of complex numbers. The sequence is multiplied by a Hanning window, which tapers it smoothly to zero at both ends, and we locate the largest peak of its Fourier transform. For the orbit of Figure \ref{fig: torus example}, we measured both frequencies on ten consecutive stretches of $10\,000$ maxima. They agree to about $10^{-9}$, and to about $10^{-10}$ when the tolerance is tightened from $10^{-12}$ to $10^{-13}$. So the frequencies change along the orbit, if at all, by less than $10^{-10}$. The two frequencies satisfy no resonance with integer coefficients up to $40$.

\section{Crossing time}
\label{app:crossing}
The quantity   $$\tau = \frac{G  M^{5/2} }{ (2 |E|)^{3/2}}$$ 
is known as the crossing time.  (See \cite{Valtonen}, p. 209, eq. (8.26).) 
Here $M$ is the total mass , $G$ the gravitational constant and $E < 0$ is the orbit's energy.
One verifies that $\tau$ 
has units of time.   Dividing a period $T$ by $\tau$ yields the  dimensionless time 
$$T^* = T/ \tau$$ refered to as `the  crossing time'. (The phrase `crossing time' arose from bringing
statistical mechanical thinking into   galactic dynamics. The formula 
is based on estimates coming from using the virial identity to  `typical' velocities $<v>$and `sizes' $<R>$
and then setting $\tau = <v>/<R>$.)
In our work we have taken $G=1$ and when masses are equal we have taken them all to be $1$ in
which case  $\tau = \frac{3^{5/2}}{2^{3/2}} \frac{1}{|E|^{3/2}}$. 
We can fix $\tau = 1$, and thus insure that our time units are crossing times 
 by insisting that $|E| = C^{2/3}$ where $C = \frac{3^{5/2}}{2^{3/2}}$.
To do this with a given brake configuration $q$ as chosen from the Anosova plane use the   scaling symmetry
$q(t) \mapsto \lambda q( \lambda^{-3/2} t)$ which takes solutions having  energy $E$ to solutions having  energy $\frac{1}{\lambda} E$.
Now $U(\lambda q) = \frac{1}{\lambda} U(q)$ from which it follows that if we scale $q$ by $U(q)/C^{2/3}$ we
are guaranteed that $|E| = C^{2/3}$ and so $\tau = 1$ and $T = T^*$.

\end{document}